\documentclass[11pt]{amsart}

\usepackage[T1]{fontenc}
\usepackage{lmodern}
\usepackage{amsmath,amssymb,amsthm,mathtools,mathrsfs}
\usepackage{tikz-cd}
\usepackage{enumitem}
\usepackage[left=3cm,right=3cm]{geometry}
\usepackage[colorlinks=true,linkcolor=blue!60!black,citecolor=green!40!black,urlcolor=blue!60!black]{hyperref}
\usepackage[capitalize,nameinlink]{cleveref}

\numberwithin{equation}{section}
\setlist[enumerate,1]{label={\upshape(\arabic*)},ref={\upshape(\arabic*)}}
\setlist[enumerate,2]{label={\upshape(\alph*)},ref={\upshape(\alph*)}}

\newcommand{\C}{\mathbb{C}}
\newcommand{\N}{\mathbb{N}}
\newcommand{\Q}{\mathbb{Q}}
\newcommand{\R}{\mathbb{R}}
\newcommand{\Z}{\mathbb{Z}}
\newcommand{\bP}{\mathbb{P}}

\newcommand{\OO}{\mathcal{O}}
\newcommand{\HH}{\mathcal{H}}
\newcommand{\TT}{\mathcal{T}}
\newcommand{\DD}{\mathcal{D}}
\newcommand{\FF}{\mathcal{F}}
\newcommand{\EE}{\mathcal{E}}

\newcommand{\MM}{\mathcal{M}}
\newcommand{\QQ}{\mathcal{Q}}
\newcommand{\cA}{\mathcal{A}}

\newcommand{\NN}{\mathcal{N}}
\newcommand{\PP}{\mathcal{P}}

\newcommand{\fM}{\mathfrak{M}}

\newcommand{\gl}{\mathfrak{gl}}

\DeclareMathOperator{\Per}{Per}
\DeclareMathOperator{\Coh}{Coh}
\DeclareMathOperator{\QCoh}{QCoh}
\DeclareMathOperator{\Perf}{Perf}
\DeclareMathOperator{\Hom}{Hom}
\DeclareMathOperator{\Ext}{Ext}
\DeclareMathOperator{\ext}{ext}

\DeclareMathOperator{\End}{End}
\DeclareMathOperator{\Aut}{Aut}
\DeclareMathOperator{\rk}{rk}
\DeclareMathOperator{\ch}{ch}
\DeclareMathOperator{\td}{td}
\DeclareMathOperator{\NS}{NS}
\DeclareMathOperator{\Num}{Num}
\DeclareMathOperator{\Pic}{Pic}
\DeclareMathOperator{\Cl}{Cl}
\DeclareMathOperator{\Sing}{Sing}

\DeclareMathOperator{\Exc}{Exc}

\DeclareMathOperator{\Hilb}{Hilb}
\DeclareMathOperator{\GL}{GL}
\DeclareMathOperator{\SL}{SL}
\DeclareMathOperator{\Rep}{Rep}
\DeclareMathOperator{\tr}{tr}
\DeclareMathOperator{\id}{id}
\DeclareMathOperator{\im}{im}
\DeclareMathOperator{\coker}{coker}
\DeclareMathOperator{\depth}{depth}
\DeclareMathOperator{\pd}{pd}
\DeclareMathOperator{\gr}{gr}
\DeclareMathOperator{\Amp}{Amp}
\DeclareMathOperator{\Stab}{Stab}

\newcommand{\lEnd}{\mathcal{E}\!\mathit{nd}}
\newcommand{\Knum}{K_{\mathrm{num}}}
\newcommand{\Halg}{H^{*}_{\mathrm{alg}}}
\newcommand{\reg}{\mathrm{reg}}
\newcommand{\wt}{\widetilde}
\newcommand{\git}{/\!\!/}

\theoremstyle{plain}
\newtheorem{thm}{Theorem}[section]
\newtheorem{theorem}{Theorem}

\newtheorem{prop}[thm]{Proposition}
\newtheorem{cor}[thm]{Corollary}
\newtheorem{lemma}[thm]{Lemma}
\theoremstyle{definition}
\newtheorem{df}[thm]{Definition}
\newtheorem{rmk}[thm]{Remark}
\newtheorem{ex}[thm]{Example}
\newtheorem{notation}[thm]{Notation}
\newtheorem{assumption}[thm]{Assumption}

\crefname{thm}{Theorem}{Theorems}
\crefname{theorem}{Theorem}{Theorems}
\crefname{prop}{Proposition}{Propositions}
\crefname{cor}{Corollary}{Corollaries}
\crefname{lemma}{Lemma}{Lemmas}
\crefname{df}{Definition}{Definitions}
\crefname{rmk}{Remark}{Remarks}
\crefname{ex}{Example}{Examples}
\crefname{notation}{Notation}{Notations}
\crefname{assumption}{Assumption}{Assumptions}
\crefname{enumi}{}{}

\title{Moduli spaces of semistable sheaves on primitive symplectic surfaces}

\author{Filippo Papallo}
\address{Universit\`a degli Studi di Genova, Dipartimento di Matematica,
Via Dodecaneso 35, 16146 Genova, Italy}
\email{papallo@dima.unige.it}

\begin{document}

\begin{abstract}
    A primitive symplectic surface is a compact surface $\Sigma$ obtained
    from a K3 surface $S$ by contracting finitely many configurations of
    $(-2)$-curves. In this paper,
    we study moduli spaces of Gieseker semistable sheaves
    on a projective such $\Sigma$ and show that, under suitable numerical
    conditions, their normalisations are primitive symplectic varieties (PSVs),
    i.e. the singular analogues of hyperk\"ahler manifolds. 
    The main idea of the proof is to compare various moduli spaces via
    the minimal resolution $\pi\colon S\to\Sigma$: indeed, 
    each such normalisation is the contraction of a moduli space of 
    twisted semistable perverse coherent sheaves on $S$, 
    which is a hyperk\"ahler manifold of
    $\mathrm{K3}^{[n]}$-type.
\end{abstract}

\maketitle
\tableofcontents

\section{Introduction}\label{sec:intro}

	Nowadays, the term `\emph{moduli space}' denotes a geometric object 
    whose points parametrise a
	prescribed mathematical structure: curves on a variety, 
	sheaves of a given rank, maps, and so on.
	In modern algebraic geometry, moduli spaces are ubiquitous
	and, when they exist, it is interesting to study their geometry.
	In particular, over the last 50 years, 
	moduli of stable sheaves gained particular interest in  
	the branch of symplectic geometry thanks to the work of Mukai \cite{Muk84},
	who proved that the moduli space of simple sheaves
	over a K3 or an abelian surface has a natural symplectic structure.
	
	A particularly important class of symplectic manifolds are 
	\emph{irreducible symplectic manifolds}, also referred to as
	\emph{hyperk\"ahler manifolds}. 
	A connected compact K\"ahler manifold $X$ is 
	\emph{irreducible symplectic} if it is simply connected
	and it is endowed with a unique (up to scalar)
	nowhere degenerate holomorphic symplectic form.
	In particular, such an $X$ is even dimensional 
	and has trivial canonical bundle,
	so it has Kodaira dimension $0$. 
	In fact, they play a fundamental role in the
	construction of all other manifolds with
	trivial first Chern class by the famous
	\emph{Beauville--Bogomolov Decomposition Theorem}:
	
	\begin{thm}[cf. {\cite{Bea83,Bog74}}]
		Let $X$ be a smooth connected compact Kähler manifold with $c_1(X) = 0$. 
		There exists a finite \'{e}tale cover of $X$ which is a product of a 
		complex torus, irreducible symplectic manifolds 
		and irreducible Calabi--Yau manifolds.
	\end{thm}
	
	Two dimensional hyperk\"ahler manifolds are exactly K3 surfaces and
	Beauville proved that Hilbert schemes of points on K3 surfaces
	are examples of higher dimensional hyperk\"ahler manifolds \cite[Thm.~{6.3}]{Bea83}.
	Hilbert schemes of points can also 
    be described as particular moduli spaces of rank $1$ sheaves of degree $0$;
	hence, one may wonder if such a rich geometry characterises also other
	moduli spaces of more general sheaves on a K3 surface. 
    It is indeed the case:
	building on the work of G\"{o}ttsche--Huybrechts~\cite{GH96} and O'Grady~\cite{OG97}, 
	Yoshioka obtained the following result.
	
	\begin{thm}[{\cite[Thm.~8.1]{Yos01}}]\label{thm:Yos}
		Let $S$ be a K3 surface and, for a fixed ample divisor $H$,
		denote by $M = M(S,H,(r,c,\chi))$ the moduli space of 
		Gieseker $H$-semistable sheaves (see \Cref{df:Gieseker}) 
		with rank $r$, first Chern class $c$ and Euler characteristic equal to $\chi$.
		For $r>0$, if the Mukai vector $v=(r,c,\chi-r)$ is primitive in $\Halg(S,\Z)$ and $H$ is general (in the sense of \Cref{df:v-general}),
		then:
		\begin{enumerate}
			\item $M \ne \emptyset$ if and only if $v^{2} :=  c^{2} - 2r(\chi-r) \ge -2$.
			\item If non-empty, $M$ is an irreducible holomorphic symplectic manifold
			of dimension $v^{2}+2$.
		\end{enumerate}
	\end{thm}
	
	Moreover, in the same work Yoshioka proves that all such moduli
	spaces are deformation equivalent to some Hilbert scheme of points
	on a K3 surface, hence they are called \emph{of $\mathrm{K3}^{[n]}$-type}:
	this is one of the four distinct deformation families of hyperk\"ahler manifolds currently known. 
    In general, providing new examples of irreducible
	symplectic manifolds is a challenging task, and many attempts have been made,
	in particular by studying other moduli spaces: 
	for instance of Bridgeland stable objects on K3 surfaces~\cite{Bri08,BM14} and of modular sheaves~\cite{OG22}
	on $\mathrm{K3}^{[n]}$-type hyperk\"ahler manifolds.
	
	In order to shed some light on the geometry of such manifolds,
	there has been a recent interest in exploring the \emph{singular} setting.
	If on the one hand this is a natural step to consider in view of the MMP,
	on the other it gives more flexibility to obtain more
	examples of varieties with similar properties to those of irreducible symplectic.
	Since the early 2000s, there have been several attempts to generalise the 
	notion of irreducible symplectic manifold, so as to include singular varieties;
	one such example is that of \emph{primitive symplectic variety}, 
	proposed by Bakker--Lehn~\cite{BL22}. 
	A \emph{primitive symplectic variety} (PSV) is a normal compact K\"ahler space $X$ 
	such that $H^{1}(X,\OO_{X})=0$ and there exists a nowhere degenerate
	holomorphic symplectic form on the smooth locus, 
	which extends along any resolution of singularities (see \Cref{df:PSV})
    and spans $H^{0}(X_{\reg},\Omega_{X_{\reg}}^{2})$.

    Some remarkable instances of primitive symplectic varieties
    also arise as moduli spaces of stable sheaves on K3 surfaces:
    for instance, as originally noted by O'Grady~\cite{OG99} and
    then studied by Kaledin--Lehn--Sorger~\cite{KLS06} and Perego--Rapagnetta~\cite{PR23}, when the polarisation $H$
    is general, but the Mukai vector is non-primitive $v=mv_{0}$,
    then $M(S,H,mv_{0})$ is a primitive symplectic variety;
    another instance is when $v$ is primitive, but $H$ is non-general
    (see Arbarello--Sacc\`a~\cite{AS18}).
    
	In dimension two, any PSV arises as a contraction of an ADE configuration
	of irreducible rational curves on a K3 surface \cite[Thm.~1.8(1)]{GPP26},
	so in the following they will be called \emph{primitive symplectic surfaces} (PSS).
	In analogy to the smooth case, 
    Hilbert schemes of points on a PSS are examples of higher dimensional PSVs \cite[Prop.~{7.6}]{GPP26}.
	The goal of the present work is to provide an analogue of
	Yoshioka's \Cref{thm:Yos} for moduli spaces of sheaves over these
    singular K3 surfaces.
	
	\begin{theorem}\label{thm:A}
	Let $\Sigma$ be a projective primitive symplectic surface
	and fix $H$ an ample Cartier divisor on $\Sigma$.
	Consider $v=(r,[c],\chi-r) \in \Z \oplus \Cl(\Sigma)/{\mathrm{tors}} \oplus \Z$, 
    with $r>0$ and $c \in \Pic(\Sigma)$.
	We denote by $M^{\star}(\Sigma,H,v)$ the moduli space of 
    Gieseker $H$-semistable sheaves with Mukai vector $v$ and
    invertible determinant (see \Cref{subsec:moduli-functors} for definitions). 
    If $v$ is primitive
    and $H$ is $v$-general (see \Cref{df:v-general}), then:
	\begin{enumerate}
		\item the space $M^{\star}(\Sigma,H,v)$ is non-empty if and only if $v^{2}\ge -2$.
		\item If $v^{2}\ge 0$, 
		the normalisation of the space 
		$M^{\star}(\Sigma,H,v)_{\mathrm{red}}$ is a primitive symplectic variety of dimension $v^{2}+2$,
		which admits a symplectic resolution by an irreducible symplectic manifold of
		$\mathrm{K3}^{[n]}$-type.
			\end{enumerate}
	\end{theorem}

In order to do so, we actually compare the space $M^{\star}(\Sigma,H,v)$ to a moduli
space built on the minimal resolution $\pi : S \to \Sigma$,
where $S$ is a K3 surface: to be more precise, 
coherent sheaves on $\Sigma$ can all be recovered from \emph{perverse coherent sheaves} on $S$,
a particular class of complexes which form an abelian subcategory 
$\Per(\pi) \subset D^{b}(S)$
such that the derived pushforward defines an exact functor
\begin{equation*}
	R\pi_{*} : \Per(\pi) \longrightarrow \Coh(\Sigma)\,,
\end{equation*}
which is essentially surjective.
Following Bridgeland's idea~\cite{Bri02} in the case of threefolds,
and then developed by Yoshioka~\cite{Yos13,Yos15} for projective surfaces,
we may define moduli stacks $\MM^{\alpha}_{\Per}(S,\widetilde{H},w)$ 
parametrising semistable perverse objects on $S$,
in which we modify the notion of stability by a 
\emph{twist} $\alpha \in \Knum(S) \otimes \Q$. In case $\alpha=[\OO_{S}]$,
we omit the superscript.
The advantage of introducing \emph{twisted} Gieseker stability 
for perverse objects is that, when $\alpha$ is chosen in a suitable way,
then these moduli spaces coincide with classical ones, for which \Cref{thm:Yos}
applies, hence a lot of their geometry is well-known.
By fixing $H$ and $v$ on the singular surface $\Sigma$, we thus build two maps
\begin{equation*}
	M^{\alpha}_{\Per}(S,\pi^{*}H,\pi^{*}v) \overset{q}{\longrightarrow}
	M_{\Per}(S,\pi^{*}H,\pi^{*}v) \overset{p}{\longrightarrow}
	M^{\star}(\Sigma,H,v)\,,
\end{equation*}
whose composition is a birational morphism. We can describe it quite explicitly:

	\begin{theorem}\label{thm:B}
	Let $\Sigma$ be a projective primitive symplectic surface
	and let $H$ and $v$ be as in \Cref{thm:A}. If $v$ is primitive, with $v^{2} \ge 0$,
	and we choose general $H \in \Amp(\Sigma)$ and $\alpha \in \Knum(S) \otimes \Q$,
    with $\alpha$ a small twist (see \Cref{lemma:general-twist}),
	then 
	\begin{equation*}
		q : M^{\alpha}_{\Per}(S,\pi^{*}H,\pi^{*}v) \longrightarrow M_{\Per}(S,\pi^{*}H,\pi^{*}v)
	\end{equation*}
	is a resolution of singularities of a primitive symplectic
	variety of dimension $v^{2}+2$ and $R\pi_{*}$ induces a morphism
	\begin{equation*}
		p : M_{\Per}(S,\pi^{*}H,\pi^{*}v) \longrightarrow M^{\star}(\Sigma,H,v)
	\end{equation*}
	which is the normalisation of $M^{\star}(\Sigma,H,v)_{\mathrm{red}}$.
	Moreover, the smooth locus of $M_{\Per}(S,\pi^{*}H,\pi^{*}v)$ coincides
	with the locus parametrising \emph{stable perverse sheaves}, which
	is mapped isomorphically to the open locus $\PP \subset M^{\star}(\Sigma,H,v)$ 
	parametrising perfect sheaves on $\Sigma$.
	\end{theorem}

	By the work of Simpson~\cite{Sim94}, moduli spaces of semistable sheaves exist
on every projective scheme, but on singular varieties their geometry is much
less understood. On Gorenstein curves of arithmetic genus one, Hern\'andez Ruip\'erez,
L\'opez Mart\'in, S\'anchez G\'omez and Tejero Prieto~\cite{HRLM+09}
constructed Fourier--Mukai transforms preserving stability and used them,
as in the smooth case, to identify Simpson moduli spaces with one another
leading to a classification of them.
The present work is closer in spirit to the one by Ishii~\cite{Ish92},
who compared moduli of stable reflexive sheaves on surfaces with rational double points with moduli of sheaves on the minimal resolution; 
for a reflexive sheaf $F$ on the singular surface, the role of the lift
$\pi^{*}F/\mathrm{tors}$ is replaced by those two-term complexes 
$E \in \Per(\pi)$ such that $R\pi_{*}E=F$.
Moduli spaces of perverse coherent sheaves were introduced by
Bridgeland~\cite{Bri02} to construct threefold flops, and they have since been
used to realise birational contractions as moduli spaces of stable objects:
for instance, Toda~\cite{Tod13} showed that every extremal contraction of a smooth projective
variety of dimension at most three is a moduli space of semistable objects with respect
to stability conditions obtained by tilting perverse coherent sheaves;
Tramel and Xia~\cite{TX22} extended this picture to surfaces containing a smooth
rational curve of self-intersection $-n$, generalising both Toda's case $n=1$
and Bridgeland's description of $(-2)$-curves on K3 surfaces~\cite{Bri08}.
In the presence of ADE singularities, Bridgeland stability conditions were
constructed by Lim and Rota~\cite{LR22} on Kleinian orbisurfaces and by
Chou~\cite{Cho25} on a projective surface with an ADE singularity and on its
minimal resolution, starting again from perverse coherent sheaves.
Here, we use a more elementary approach by defining Gieseker stability
on perverse coherent sheaves; by a Large Volume Limit type result, 
this is indeed a special case of the stability built in \cite{Cho25}.

Recently, Fantechi and Mir\'o-Roig~\cite{FM25} extended Mukai's theorem to
singular K3 surfaces: the moduli space of simple \emph{perfect} sheaves is smooth
and carries a non-degenerate holomorphic $2$-form induced by Serre duality,
which is closed whenever the polarised surface is smoothable.
As all PSS are smoothable, this ensures the locus
$\PP \subset M^{\star}(\Sigma,H,v)$ carries a symplectic form,
yet we may prove it in a different way, thanks to the maps $q$ and $p$.

For an integer $n \ge 1$, one can recover the (reduced) Hilbert scheme of $n$ points
on a PSS $\Sigma$ as the moduli space $M^{\star}(\Sigma,H,v)$, with $v=(1,0,1-n)$.
Relying on a different approach, this can be studied locally 
in terms of quiver representations: in \cite{CGSS21},
Craw--Gammelgaard--Gyenge--Szendr\H{o}i realised the (reduced)
Hilbert scheme of $n$ points on a Kleinian singularity $\C^{2}/\Gamma$ as a
Nakajima quiver variety for the framed McKay quiver; they deduced that it is irreducible and normal and admits a unique
projective symplectic resolution;
along these lines, Gammelgaard~\cite{Gam26} described moduli of framed sheaves
on compactified Kleinian singularities as quiver varieties.
Quiver techniques have been exploited also in important works
about moduli spaces of stable sheaves (and objects) on K3 surfaces,
such as \cite{KLS06,AS18,AS25}, in order to understand their singularities.

Thus, we combine these two points of view: 
perverse coherent sheaves provide global moduli spaces on the resolution, 
while quiver varieties describe their singularities locally.

\subsection*{Structure of the paper}
We recall the basic properties of canonical singularities on surfaces in \Cref{sec:RDP} 
and then in \Cref{sec:lattice} we review the relationship between 
the numerical Grothendieck group of $\Sigma$ and the one of its resolution $S$,
so then we introduce their Mukai lattices, the group containing all
numerical invariants of the objects we want to parametrise.
We conclude the background material by presenting in more detail
the notion of primitive symplectic variety in \Cref{sec:PSV} and
a useful criterion to prove that a variety is primitive symplectic.
In \Cref{sec:Per,sec:stability} we explore the main technical tool of the work,
namely perverse coherent sheaves on $S$ and, afterwards, we introduce
different notions of stability for such objects; the aim of the
section is to link such new notions to the classical stability
on the singular surface $\Sigma$. Their moduli spaces are then
studied in \Cref{sec:moduli}, where the main results are proved.
The final \Cref{ax:Bridgeland} shows how to relate Gieseker stability
on perverse coherent sheaves with Bridgeland stability conditions.

\subsection*{Acknowledgements}
I would like to thank my advisor Prof. A. Perego for suggesting
such an interesting problem to me, for his guidance and for listening
during the writing process. I am grateful to A. Borri for
helping me with perverse sheaves and good moduli, 
and N. Vilches for stability on resolutions of surface singularities.
Among others, I thank V. Bertini, A. Frassineti, A.C. L\'{o}pez Mart\'{i}n, A. Padellini
for stimulating conversations.

\subsection*{AI disclosure}
The strategy and main results of the paper have been laid out by the author.
The assistance of the AI model Claude (Anthropic) was used to correct proofs
from the suggested references and polish computations; 
moreover, it helped in improving the English exposition.
All claims have been verified by the author, 
who takes full responsibility for the content.

\subsection*{Conventions}
For the whole paper, we work over the field $\C$ of complex numbers. 
A \emph{variety} is an integral separated scheme of finite type over $\C$; 
unless otherwise stated, varieties are normal and
quasi-projective.

\section{Normal surface singularities}\label{sec:RDP}

We start the background material by reviewing many different types of singularities.
Since the varieties we will consider are all normal,
the singular locus lives in codimension $2$, at least.
In particular, when considering a normal surface $\Sigma$, its singularities
are isolated points and we will see that many apparently different notions 
are actually equivalent.
We start with a class of singularities that are very important for the
minimal model program.

\begin{df}[{\cite{Rei87}}]
A normal variety $X$ has \emph{canonical singularities} if
\begin{enumerate}[label=(\alph*)]
\item the canonical divisor $K_{X}$ is $\Q$-Cartier, i.e.\ $rK_{X}$ is Cartier for some
integer $r\ge1$;
\item given any resolution of singularities $f\colon Y\to X$, with
prime exceptional divisors $E_{j}$, one has
\begin{equation*}
rK_{Y}=f^{*}(rK_{X})+ r \sum_{j} a_{j}E_{j} \,,
\end{equation*}
with $a_{j} \ge 0$, for all $j$.
\end{enumerate}
\end{df}

A nice property regarding canonical singularities
is that they are rational~\cite[Thm.~5.22]{KM98}.

\begin{df}
A normal variety $X$ has \emph{rational singularities} if, for any
resolution of singularities $f\colon Y\to X$, it holds $R^{p}f_{*}\OO_{Y}=0$, for all $p>0$
(see \cite[\S 5.1]{KM98}).
\end{df}

Since $X$ is normal and $f$ is proper and birational, by Zariski's Main
Theorem \cite[III.11.4]{Har77} one deduces that $f_{*}\OO_{Y}=\OO_{X}$, 
hence $X$ has rational singularities if and only if
\begin{equation}\label{eq:rational-sing}
Rf_{*}\OO_{Y}\simeq\OO_{X}.
\end{equation}
In dimension two, canonical surface singularities are exactly the \emph{ADE singularities}, 
which we now recall.

\begin{df}\label{df:ADE}
A point $x$ of a normal surface $\Sigma$ is an \emph{ADE singularity}
(also called \emph{Du Val singularity}, \emph{Kleinian singularity} or
\emph{rational double point}) if the germ $(\Sigma,x)$ is analytically isomorphic to
the quotient $(\C^{2}/G,0)$, 
for a non-trivial finite subgroup $G\subset\SL(2,\C)$. 
Equivalently, $(\Sigma,x)$
is analytically isomorphic to the germ at the origin of the hypersurface $\{f=0\}\subset\C^{3}$,
where $f$ is one of the following:
\begin{align*}
&A_{n} \, : \, x^{2}+y^{2}+z^{n+1} \quad (n\ge1)\,, \\
&D_{n} \, : \, x^{2}+y^{2}z+z^{n-1} \quad (n\ge4)\,,\\
&E_{6} \, : \, x^{2}+y^{3}+z^{4},\\
&E_{7} \, : \, x^{2}+y^{3}+yz^{3},\\
&E_{8} \, : \, x^{2}+y^{3}+z^{5}.
\end{align*}
\end{df}

ADE singularities can also be defined in higher dimension, but we shall not need this;
these singularities are Gorenstein (hence Cohen--Macaulay), 
and the minimal resolution $\pi : S \to \Sigma$ is crepant. 
For a normal surface singularity $(\Sigma,x)$ the following are equivalent
(see \cite[\S 4.2]{KM98},\cite[Ch.~III]{BHPV04}):
\begin{enumerate}[label=(\roman*)]
\item $x$ is an ADE singularity;
\item $x$ is a canonical singularity;
\item $x$ is rational and Gorenstein;
\item the exceptional curves of the minimal resolution of $(\Sigma,x)$ are smooth rational
curves of self-intersection $-2$.
\end{enumerate}

\begin{prop}\label{prop:ADE-resolution}
Let $x\in\Sigma$ be an ADE singularity and let $\pi\colon S\to\Sigma$ be the minimal
resolution of a neighbourhood of $x$.
\begin{enumerate}
\item \label{item:ADE-curves}
The reduced fibre 
$$\pi^{-1}(x)_{\mathrm{red}}=C^{x}_{1}\cup \dots \cup C^{x}_{n}$$ is a union of
smooth rational curves with $(C^{x}_{i})^{2}=-2$, 
any two of which meet transversally in at most
one point, with no three through a common point. 
The dual graph of the configuration is the
Dynkin diagram of type $A_{n}$, $D_{n}$, $E_{6}$, $E_{7}$ or $E_{8}$, 
respectively, and
$K_{S}=\pi^{*}K_{\Sigma}$ near $\pi^{-1}(x)$.
\item \label{item:ADE-negdef}
The intersection matrix $A_{x}:=(C^{x}_{i}\cdot C^{x}_{j})_{i,j}$ is negative definite
and the lattice 
$$\Lambda_{x}:=\bigoplus_{i=1}^{n}\Z \, C^{x}_{i}$$ 
endowed with the intersection form 
is the ADE root lattice (with the opposite form). 
Under this identification, the classes $C_{i}$
correspond to the simple roots, the classes $D\in\Lambda_{x}$ with $D^{2}=-2$ to the roots,
and the effective ones to the positive roots.

\item \label{item:ADE-fundamental}
There is a unique smallest non-zero effective divisor $Z_{x}=\sum_{i}a_{i}C_{i}$ with
$Z_{x}\cdot C_{i}\le0$ for all $i$, called the \emph{fundamental cycle} of $x$ \cite{Art62}. 
Its coefficients are $a_{i}\ge1$ and $Z_{x}^{2}=-2$.

\item \label{item:ADE-fibre}
It holds $\mathfrak{m}_{x}\OO_{S}=\OO_{S}(-Z_{x})$,
i.e.\ $Z_{x}$ is the scheme-theoretic fibre of $\pi$ over $x$. Moreover $p_{a}(Z_{x})=0$, so
$\chi(\OO_{Z_{x}})=1$.
\end{enumerate}
\begin{proof}
Item~\ref{item:ADE-curves} is the classical description of the minimal resolution 
of a rational double point, see \cite[Ch.~III]{BHPV04}; 
crepancy follows from $C_{i}^{2}=-2$ and adjunction. 
By \cite[\S 1]{Mum61}, the intersection matrix of exceptional curves 
for the resolution of any normal surface singularity is always negative definite;
conversely, by Grauert's Criterion~\cite[Thm.~{III.2.1}]{BHPV04}, 
a connected configuration with negative definite intersection matrix is contractible. 
The identification with the Cartan
matrix follows from~\ref{item:ADE-curves}, since $(C_{i}^{x})^{2}=-2$ 
and $C^{x}_{i}\cdot C^{x}_{j}\in\{0,1\}$, for $i \ne
 j$. Item~\ref{item:ADE-fundamental} is due to Artin \cite{Art62,Art66}: the
fundamental cycle is the unique effective anti-nef root, and
rationality of $x$ is equivalent to $p_{a}(Z_{x})=0$. 
Item~\ref{item:ADE-fibre} is \cite[Thm.~4]{Art66}.
\end{proof}
\end{prop}

The following elementary fact will be useful for future computations.

\begin{lemma}[{\cite[Lemma~{3.39}]{KM98}}]\label{lemma:Zariski}
Let $D=\sum_{i}d_{i}C^{x}_{i}\in\Lambda_{x}\otimes\Q$ 
be such that $D \cdot C^{x}_{i}\le 0$, for all $i$.
Then $D$ is effective, i.e. $d_{i}\ge 0$ for all $i$.
\begin{proof}
Write $D=D_{+}-D_{-}$, with $D_{+}$ and $D_{-}$ effective  and without common components;
notice in particular that $D_{+}\cdot D_{-}\ge 0$. 
Since $D_{-}$ is effective, by assumption $D \cdot D_{-}\le 0$; 
on the other hand 
 $$D \cdot D_{-}=D_{+}\cdot D_{-}-D_{-}^{2}\ge-D_{-}^{2}\,.$$ 
Hence $D_{-}^{2}\ge 0$, so $D_{-}=0$ by negative definiteness of $\Lambda_{x}$.
\end{proof}
\end{lemma}

\begin{notation}\label{not:global}
From now on, $\Sigma$ will denote a normal projective surface 
with ADE singularities $\Sing(\Sigma) = \{x_{1},\dots,x_{k}\}$, 
and $\pi : S \to \Sigma$ is its minimal resolution.
We will write $\Exc(\pi)$ for its exceptional locus and
$C \subset \Exc(\pi)$ for the irreducible exceptional curves.
By \emph{the ADE sublattice} of $\pi$ we mean
\begin{equation*}
	\Lambda:= \bigoplus_{x\in\Sing(\Sigma)} \Lambda_{x} 
	= \bigoplus_{C \subset \Exc(\pi)} \Z \, C \subset \NS(S)\,,
\end{equation*}
which is negative definite; notice that, for $x \ne y$, the sublattices 
$\Lambda_{x}$ and $\Lambda_{y}$ are orthogonal to each other. 
We denote by $A$ the intersection matrix of $\Lambda$ and $A_{x}$ its restriction
to $\Lambda_{x}$, for the singular point $x$. 
The \emph{saturation of the lattice $\Lambda$} is the sublattice 
	\begin{equation*}
		\Lambda^{s} := (\Lambda \otimes \Q) \cap \NS(S)
		= \{ \lambda \in \NS(S) \,|\  m\lambda \in \Lambda\,, \text{ for an integer } 
		m \ge 1 \}\,.
	\end{equation*}
Since $\Lambda$ is non-degenerate, $\NS(S)_{\Q} = \Lambda^{\perp}_{\Q}\oplus\Lambda_{\Q}$,
where $\Lambda^{\perp}\subset\NS(S)$ denotes its orthogonal complement. 
\end{notation}

\subsection{Homological algebra on normal surfaces}
We are interested in studying sheaves on the singular surface $\Sigma$.
On a singular variety $X$, many nice homological properties of the smooth setting fail. 
We therefore distinguish between \emph{perfect} and \emph{non-perfect} sheaves: 
a sheaf $E \in \Coh(X)$ is \emph{perfect} if it is perfect as an object in $D(X)$,
that is $E$ is quasi-isomorphic to a bounded complex $\EE^{\bullet} \in D^{b}(X)$ 
of locally free  sheaves of finite rank. Given $x \in X$,
we say $E$ is \emph{perfect at $x$} if the restriction $E\vert_{U}$
to a neighbourhood of $x$ is perfect.
The following important result relates the projective dimension of
a sheaf at a point $x$ in terms of the depth of the local ring $\OO_{X,x}$.

\begin{thm}[Auslander--Buchsbaum formula]\label{thm:AB}
Let $R$ be a Noetherian local ring and $M\neq0$ a finitely generated $R$-module of finite
projective dimension. Then
\begin{equation}\label{eq:AB-formula}
\pd_{R}(M)+\depth(M)=\depth(R).
\end{equation}
\end{thm}

\begin{cor}\label{cor:AB}
Let $\Sigma$ be a normal surface, $x\in\Sigma$ a closed point and $F$ a coherent sheaf.
Assume $F$ is perfect at $x$; then $\pd(F_{x}) \le 2$. Moreover:
\begin{itemize}
	\item	if $F$ is torsion-free, then $\pd(F_{x}) \le 1$; 
	\item	if $F$ is reflexive, then $F$ is locally free at $x$.
\end{itemize}
In particular, a reflexive sheaf on $\Sigma$ is perfect if and only if it is locally free.
\begin{proof}
A normal surface is Cohen--Macaulay, so $\depth\OO_{\Sigma,x}=2$. Torsion-free (resp.\
reflexive) modules over a normal surface singularity have depth at least $1$ (resp.\ $2$),
so the claim follows from the Auslander--Buchsbaum formula~\eqref{eq:AB-formula}.
\end{proof}
\end{cor}

By the Auslander--Buchsbaum--Serre Theorem,
every coherent sheaf on a smooth surface is perfect, 
and torsion-free sheaves have locally
free resolutions of length at most one. 
On the other hand, at a singular point $x \in \Sigma$, 
neither $\OO_{x}$ nor $\mathfrak{m}_{x}$ is perfect.

\begin{lemma}\label{lemma:Lpi-perfect}
Let $F$ be a torsion-free perfect sheaf on $\Sigma$. Then $L\pi^{*}F\simeq\pi^{*}F$.
\begin{proof}
By \Cref{cor:AB}, there exists a  resolution 
$0 \to P_{1} \xrightarrow{\varphi}P_{0} \to F\to 0$ by free modules of finite rank,
so $L\pi^{*}F$ is represented by the two-term complex $[\pi^{*}P_{1}\to\pi^{*}P_{0}]$. 
The claim follows by showing the cohomology sheaf $\HH^{-1}$ vanishes:
since $\pi$ is an isomorphism outside the exceptional locus, then $\pi^{*}\varphi$
is injective on the complement of $\Exc(\pi)$; this means $\ker \pi^{*}\varphi$
is a torsion subsheaf of  $\pi^{*}P_{1}$, which is locally free,
thus it must be zero.
\end{proof}
\end{lemma}

\subsection{Derived functors}

Let $f : X\to Y$ be a morphism of Noetherian schemes. The left exact functor
$f_{*} : \QCoh(X)\to\QCoh(Y)$ induces an exact functor of triangulated categories
	$$Rf_{*} : D^{+}(\QCoh(X))\to D^{+}(\QCoh(Y)) \,.$$ 
If $f$ is projective, then for every
$F \in \Coh(X)$ the sheaves $R^{p}f_{*}F$ are coherent \cite[III.8.8]{Har77}, and they vanish
for $p$ larger than the maximal dimension of the fibres of $f$ \cite[III.11.2]{Har77}.
This implies that $Rf_{*}$ restricts to an exact functor
	$$Rf_{*} : D^{b}(X) \to D^{b}(Y) \,,$$
where we set $D^{b}(X):=D^{b}(\Coh(X))$.

On the other hand, the right exact functor $f^{*}$ induces
	$$Lf^{*}\colon D^{-}(\Coh(Y))\to D^{-}(\Coh(X)) \,,$$ 
which is left adjoint to $Rf_{*}$ \cite[p.~83]{Huy06}. 
If $Y$ is singular, $Lf^{*}$ does not preserve bounded complexes in general.

If $X$ has \emph{rational singularities} and $\pi : \wt{X}\to X$ is a resolution, 
then on $D^{-}(\Coh(X))$ there is a natural isomorphism $R\pi_{*}L\pi^{*} \simeq \id$: 
indeed, for every $K\in D^{-}(\Coh(X))$,
the projection formula \cite[Tag~08EU]{Stacks} and \eqref{eq:rational-sing} yield
\begin{equation*}
	R\pi_{*}L\pi^{*}K
	\simeq R\pi_{*}(\OO_{\wt{X}}\otimes^{L}L\pi^{*}K)
	\simeq R\pi_{*}\OO_{\wt{X}}\otimes^{L}K
	\simeq \OO_{X} \otimes^{L} K 	
	\simeq K \,.
\end{equation*}
It follows that $L\pi^{*}$ is fully faithful
and there is a semiorthogonal decomposition
\begin{equation*}
	D^{-}(\Coh(\wt{X}))
	= \langle\ker R\pi_{*},\,L\pi^{*}D^{-}(\Coh(X)) \rangle.
\end{equation*}
To compute derived direct images, we will exploit the spectral sequence
\begin{equation}\label{eq:ss}
	E_{2}^{p,q} = R^{q}\pi_{*}\big(\HH^{p}(K)\big)
	\Longrightarrow\HH^{p+q}(R\pi_{*}K)\,,
	\quad \text{ for } K \in D^{-}(\Coh(\wt{X}))\,,
\end{equation}
where $\HH^{p}$ denotes the $p$-th cohomology sheaf with respect to the standard
$t$-structure. For instance, for $E\in\Coh(X)$ and $L^{p}\pi^{*}E:=\HH^{p}(L\pi^{*}E)$, 
one obtains
\begin{equation*}
	E_{2}^{p,q}=R^{q}\pi_{*}(L^{p}\pi^{*}E) \Longrightarrow
	\begin{cases}
		E\,, \quad &\text{if } p+q=0\,,\\
		0\,, \quad &\text{otherwise}\,.
	\end{cases}
\end{equation*}

When $\pi : S \to \Sigma$ is the minimal resolution of a normal projective surface with
ADE singularities, perfectness on $\Sigma$ can be detected on a lift on the resolution.

\begin{lemma}[{\cite[Lemma~2.5]{KKS22}}]\label{lemma:perf}
For $E\in D^{b}(S)$, the following are equivalent:
\begin{enumerate}
	\item $R\pi_{*}E$ is a perfect complex and $E\simeq L\pi^{*}R\pi_{*}E$;
	\item $\Ext^{*}(E,\OO_{C}(-1))=0$, for every irreducible exceptional curve $C \subset \Exc(\pi)$.
\end{enumerate}
\end{lemma}

\subsection{Serre Duality}

Rational double point singularities are Gorenstein, 
a property which guarantees the existence of a duality theorem. 
If $X$ is a Gorenstein projective variety, then $\omega_{X}$ is a line bundle. 
For $F \in \Coh(X)$ perfect, with a finite locally free resolution $\FF^{\bullet}\to F$, 
there are natural maps \cite[Lemma~2.9]{FM25}
\begin{equation*}
	i : \OO_{X}\to\lEnd(F)\,,
	\quad	\tr : \lEnd(F)\to\OO_{X}\,,
\end{equation*}
inducing $i : H^{p}(X,\OO_{X}) \to \Ext^{p}(F,F)$ and
$\tr : \Ext^{p}(F,F) \to H^{p}(X,\OO_{X})$, 
which satisfy $$\tr \circ i = \rk(F)\cdot\id_{H^{p}(X,\OO_{X})}\,.$$ 
Hence, if $\rk(F)>0$, there are canonical decompositions
\begin{equation*}
	\Ext^{p}(F,F) \simeq \Ext^{p}(F,F)_{0 }\oplus H^{p}(X,\OO_{X})\,,
\end{equation*}
where we set $\Ext^{p}(F,F)_{0}:=\ker(\tr)$.
Then, one can show that the following duality holds,
in analogy to the smooth case \cite[Lemma~2.10]{FM25}.

\begin{thm}[Serre duality]\label{thm:SD}
Let $X$ be a Gorenstein projective variety of dimension $n$ 
and $F, G \in \Coh(X)$. 
If $F$ is perfect, then there are functorial isomorphisms
\begin{equation*}
	\Ext^{p}(F,G)\simeq\Ext^{n-p}(G,F\otimes\omega_{X})^{\vee}\,,
	\quad\text{for all } p\in\Z.
\end{equation*}
If $G$ is perfect as well, the pairing is induced by Yoneda product followed by the trace,
\begin{equation*}
\Ext^{p}(F,G)\otimes\Ext^{n-p}(G,F\otimes\omega_{X})\longrightarrow
\Ext^{n}(F,F\otimes\omega_{X})\xrightarrow{\ \tr\ }H^{n}(X,\omega_{X})\simeq\C.
\end{equation*}
\end{thm}

\section{The algebraic Mukai lattice}\label{sec:lattice}

Since the aim of the present work is to study moduli
spaces of semistable sheaves and objects,
if we want these to exist we will need 
to fix some invariants for the objects we want to parametrise.
In case of a projective normal surface, such numerical invariants
are collected in the \emph{Mukai lattice}, which we will now describe.

Let $X$ be a projective scheme. 
For $P,E\in D^{b}(X)$, with $P$ a perfect complex, we set
	\begin{equation}\label{eq:Euler-pair}
		\chi(P,E):=\sum_{i}(-1)^{i}\dim\Hom(P,E[i]),
	\end{equation}
which is finite by perfectness of $P$. This defines a pairing
\begin{equation*}
	\chi : K_{0}(\Perf(X))\times K_{0}(D^{b}(X))\longrightarrow\Z.
\end{equation*}
We let the radical be denoted by
	$$N_{X}:= \{x \in K_{0}(D^{b}(X))\mid\chi(P,x)=0\ \text{for all } P\in\Perf(X)\}$$ 
and define the \emph{numerical Grothendieck group} as the quotient $\Knum(X):=K_{0}(D^{b}(X))/N_{X}$.
If $X$ is smooth, then $\Perf(X)=D^{b}(X)$ and, for a smooth projective surface $S$, 
there is an isomorphism \cite[Example~3.5]{Kuz17}
\begin{equation}\label{eq:Knum(S)-iso}
\Knum(S)\xrightarrow{\ \sim\ }\Z\oplus\Num(S)\oplus\Z,\qquad
[E]\longmapsto\big(\ch_{0}(E),\ch_{1}(E),\chi(S,E)\big),
\end{equation}
where $\Num(S)=\NS(S)/{\equiv}$ is the group of divisors modulo numerical equivalence.

Let now $S$ be a K3 surface. Since $H^{1}(S,\OO_{S})=0$ and
$H^{2}(S,\Z)$ is torsion-free, then $\Num(S)=\NS(S)$. 
The Todd class $\td(S)=(1,0,2)$ has integral square root
$\sqrt{\td(S)}=(1,0,1)$, so one can replace the above isomorphism
by the \emph{Mukai vector}
	\begin{equation*}
		v(E) := \ch(E)\sqrt{\td(S)}
	\end{equation*}
with values in the \emph{algebraic Mukai lattice}
$$\Halg(S,\Z):=H^{0}(S,\Z)\oplus\NS(S)\oplus H^{4}(S,\Z)\,.$$
When $E$ is a coherent sheaf on $S$, it reads
\begin{equation*}
    v(E) = \big( \rk(E), c_{1}(E), \chi(S,E)-\rk(E)\big)\,,
\end{equation*}
and it induces an isomorphism $v:\Knum(S) \simeq \Halg(S,\Z)$,
so sometimes we will abuse notation
by identifying Grothendieck group and Mukai lattice. 
The \emph{Mukai pairing}
	\begin{equation}\label{eq:Mukai-pairing}
		\langle (r,c,a), (r',c',a') \rangle := c \cdot c'-ra'-r'a
	\end{equation}
makes $\Halg(S,\Z)$ into an even lattice of signature $(2,\rho(S))$ and, by
Hirzebruch--Riemann--Roch, it is compatible with the Euler pairing \eqref{eq:Euler-pair}:
for all $E,F \in D^{b}(S)$, it holds
	\begin{equation}\label{eq:HRR}
		\chi(E,F) = -\langle v(E), v(F) \rangle\,.
	\end{equation}

\subsection{Divisors on $\Sigma$}
We return to the setting of \Cref{not:global} and assume moreover that $S$ is a K3 surface.
Since $\Sigma$ is normal, restriction to the smooth locus $\Sigma_{\reg}$ gives isomorphisms
$\Cl(\Sigma) \simeq \Cl(\Sigma_{\reg}) \simeq \Pic(\Sigma_{\reg})$ \cite[II.6.5, II.6.16]{Har77}.

\begin{lemma}\label{lemma:Cl-Pic}
	Let $\pi : S \to \Sigma$ be the crepant resolution, with $S$ a K3 surface.
	\begin{enumerate}
		\item \label{item:Cl}
		The pushforward of divisors induces a short exact sequence
	\begin{equation*}
	0 \longrightarrow \Lambda \longrightarrow\
	\NS(S) \xrightarrow{\pi_{*}}
	\Cl(\Sigma) \longrightarrow 0\,.
	\end{equation*}
		In particular, the torsion subgroup of $\Cl(\Sigma)$ is $\Lambda^{s}/\Lambda$, 
		which is trivial if and only if $\Lambda\subset\NS(S)$ is primitive.
		
	\item \label{item:Pic}
	The pullback $\pi^{*} : \Pic(\Sigma) \to \NS(S)$ is injective, 
	with image $\Lambda^{\perp}$.
	
	\item \label{item:Mumford}
		For every $D \in \Cl(\Sigma)$ there is a unique $\pi^{*}D\in\Lambda^{\perp}_{\Q}$, 
		the \emph{Mumford pullback}, such that $\pi_{*}\pi^{*}D=D$ in $\Cl(\Sigma)_{\Q}$.
		One can define a rational number $D\cdot D':=\pi^{*}D\cdot\pi^{*}D'$, called 
		\emph{Mumford's intersection product} \cite[\S II]{Mum61}, 
		which agrees with the usual one if $D$ and $D'$ are Cartier. 
		A Weil divisor is numerically trivial if and only if its class is torsion, and
\begin{equation*}
\Cl(\Sigma)/{\equiv}\;=\;\Cl(\Sigma)/\mathrm{tors}\;\simeq\;\NS(S)/\Lambda^{s}.
\end{equation*}
\end{enumerate}
\end{lemma}

\begin{proof}
Every prime divisor on $\Sigma$ is the pushforward of its strict transform,
so $\pi_{*}\colon\mathrm{Div}(S)\to\mathrm{Div}(\Sigma)$ is surjective, 
with kernel generated by the exceptional divisors. 
If $\pi_{*}D=\mathrm{div}(\varphi)$, then $D-\mathrm{div}(\pi^{*}\varphi)$ is exceptional; 
hence the kernel of $\Pic(S)\to\Cl(\Sigma)$ is the image of $\Lambda$, and
$\Lambda\to\Pic(S)=\NS(S)$ is injective by negative definiteness. 
The torsion of $\NS(S)/\Lambda$ is $\Lambda^{s}/\Lambda$, so \ref{item:Cl} follows.

For \ref{item:Pic}, notice that $\pi_{*}\pi^{*}L=L$ implies $\pi^{*}$ is injective, 
and clearly $\pi^{*}L\cdot C = 0$ for every exceptional curve $C$ by the projection formula.
Conversely, let $L\in\Pic(S)$ with $L\cdot C=0$ for all $C$. 
For $x \in \Sing(\Sigma)$ choose a contractible Stein neighbourhood $U$ of $x$; 
then $\wt{U}:=\pi^{-1}(U)$ retracts onto $\pi^{-1}(x)$. 
Since $x$ is rational, $H^{i}(\wt{U},\OO)=H^{0}(U,R^{i}\pi_{*}\OO_{S})=0$ for $i=1,2$,
so the exponential sequence gives 
$$\Pic(\wt{U})\simeq H^{2}(\wt{U},\Z)\simeq H^{2}(\pi^{-1}(x),\Z)\,.$$ 
As $L \cdot C=0$ for every exceptional curve $C\subset\pi^{-1}(x)$, 
then  $L$ is trivial near each exceptional fibre, 
which means $\pi_{*}L$ is invertible and hence $L\simeq\pi^{*}\pi_{*}L$.

Uniqueness and existence in item \ref{item:Mumford}  follow from
$\NS(S)_{\Q}=\Lambda^{\perp}_{\Q}\oplus\Lambda_{\Q}$ and \ref{item:Cl}. 
If $D$ is numerically trivial, then $\pi^{*}D=0$ and any lift lies in 
$\Lambda_{\Q} \cap \NS(S)  =\Lambda^{s}$,
which implies $D$ is torsion by~\ref{item:Cl}; the converse is clear.
\end{proof}

The values of the Mumford's intersection product
actually lie in a discrete subgroup of $\Q$: 
indeed, for any two Weil divisors $D, D' \in \Cl(\Sigma)$, one can show that
\begin{equation*}
    D \cdot D' \in \frac{1}{| \operatorname{disc} \Lambda |} \Z\,.
\end{equation*}

\begin{rmk}\label{rmk:Cl-vs-Pic}
By \Cref{lemma:Cl-Pic}, the group of Cartier divisors on $\Sigma$
identifies as $\Pic(\Sigma) \simeq \Lambda^{\perp}$ and embeds into
$\Cl(\Sigma)\simeq\NS(S)/\Lambda$ with finite cokernel.
In general $\Pic(\Sigma) \ne \Cl(\Sigma)$, and $\Cl(\Sigma)$ may have torsion;
in particular, the class of a Weil divisor in $\Cl(\Sigma)$
carries more information than its numerical class.
\end{rmk}

\begin{ex}[Kummer lattice]\label{ex:Kummer-lattice}
Let $A$ be a projective abelian surface and consider 
the involution $\iota=-\id_{A}$.
The quotient $\Sigma:=A/\iota$ is a normal projective surface
with $16$ singular points, all of type $A_{1}$,
corresponding to the fixed points for the involution.
The minimal resolution $\pi : S \to \Sigma$ is a K3 surface, 
known as \emph{Kummer surface} $S=\mathrm{Km}(A)$.
The symplectic form of $A$ is $\iota$-invariant, 
so it descends to $\Sigma_{\reg}$,
and $\Sigma$ is a projective PSS by \Cref{thm:PSS}.

The 16 fixed points are exactly $A[2]$, 
the $2$-torsion points of the abelian surface; 
this set can be given the structure of a $4$-dimensional
affine space over $\Z/2\Z$.
For any $x \in A[2]$, we denote by $E_{x}$ 
the corresponding exceptional curvesuch that $\pi(E_{x}) = [x]$.
They are pairwise disjoint, so the ADE lattice is the direct sum
\begin{equation*}
	\Lambda=\bigoplus_{a\in A[2]}\Z E_{a}\simeq A_{1}^{\oplus16}\,,
    \quad \text{with } \Lambda^{\vee}/\Lambda\simeq(\Z/2\Z)^{16}\,
\end{equation*}
because it holds $E_{a}^{2} = -2$ for all $a \in A[2]$.
For a subset $W \subseteq A[2]$, set 
$$e_{W}:=\frac{1}{2}\sum_{a\in W}E_{a} \in \frac{1}{2} \Lambda \,.$$
By Nikulin's description of the Kummer lattice \cite{Nik75},
$e_{W}\in\NS(S)$ if and only if $W$ is either empty, the whole $A[2]$,
or one of the $30$ affine hyperplanes of $A[2]$,
thus its saturation $\Lambda^{s}$ is generated by $\Lambda$ and these classes.
Hence \Cref{lemma:Cl-Pic}\ref{item:Cl} yields
\begin{equation*}
	\Cl(\Sigma)_{\mathrm{tors}}\simeq\Lambda^{s}/\Lambda\simeq(\Z/2\Z)^{5}\,,
\end{equation*}
whose non-zero elements are the $31$ classes $\tau_{W}:=\pi_{*}e_{W}$,
where is either $W=A[2]$ or $W$ an affine hyperplane; none of them is Cartier.
Geometrically, $\tau_{W}$ is the class of a double cover of $\Sigma$
branched exactly over the points $\pi(E_{a})$, $a \in W$, and \'etale elsewhere; for $W=A[2]$ this is the quotient map $A \to \Sigma$.

Finally, $H^{2}(A,\Z)$ is primitively embedded in $H^{2}(S,\Z)$
as a sublattice isometric to $H^{2}(A,\Z)(2)$, 
whose orthogonal complement is $\Lambda^{s}$.
In view of \Cref{lemma:Cl-Pic}\ref{item:Pic}, one identifies
\begin{equation*}
	\Pic(\Sigma)\simeq\Lambda^{\perp}\simeq\NS(A)(2)\,.
\end{equation*}
For instance, if $\NS(A)=\Z L$ with $L^{2}=2d$, then $\rho(S)=17$,
$\Pic(\Sigma)=\Z H$ with $H^{2}=4d$, and $\Cl(\Sigma)/\mathrm{tors}\simeq\NS(S)/\Lambda^{s}$ has rank one.
\end{ex}

\begin{prop}\label{prop:Knum}
	The derived pushforward induces a short exact sequence
	\begin{equation}\label{eq:ses-pi}
		0 \longrightarrow \Lambda^{s}
		\longrightarrow \Knum(S) \xrightarrow{ \ R\pi_{*} \ } 
		\Knum(\Sigma) \longrightarrow 0\,,
	\end{equation}
	where $\Lambda^{s} \hookrightarrow \Knum(S)$ 
	is given by $D \mapsto (0,D,0)$;
	for any irreducible curve $C \subset \Exc(\pi)$, 
	this corresponds to the class $[\OO_{C}(-1)]$. 
\begin{proof}
Given $x\in K_{0}(D^{b}(S))$, for any perfect complex $P$
adjunction yields the equation
	$$\chi(P,R\pi_{*}x)=\chi(L\pi^{*}P,x)\,,$$ 
where $L\pi^{*}P$ is again perfect; 
hence, $R\pi_{*}$ maps the radical $N_{S}$ to $N_{\Sigma}$,
which implies it descends to a homomorphism $\Knum(S)\to\Knum(\Sigma)$. 
Moreover, it is easy to see this is surjective:
indeed, given the class $[F] \in \Knum(\Sigma)$ of a coherent sheaf $F$,
the unit $F \to \pi_{*}\pi^{*}F$ 
is an isomorphism away from finitely many
(singular) points $x_{1}, \dots, x_{N}$;
since $R\pi_{*}\pi^{*}F\simeq\pi_{*}\pi^{*}F$ 
(see \Cref{lemma:R1-zero}), 
for suitable $k_{i}\in\Z$ one gets 
$$[F]-R\pi_{*}[\pi^{*}F] = \sum_{i=1}^{N} k_{i}[\OO_{x_{i}}]$$ 
and each skyscraper sheaf lies in the image of the direct image
because $\OO_{x_{i}} = R\pi_{*}\OO_{Z_{x_{i}}}$.

In the coordinates $(\rk,\ch_{1},\chi)$, an element $x=(r,D,s)\in\Knum(S)$ 
lies in the kernel of $R\pi_{*}$ if and only if 
$\chi(L\pi^{*}P,x)=0$, for all $P \in \Perf(\Sigma)$. 
By taking $P=\OO_{p}$, with $p\in\Sigma$ a regular point, 
then $v(\OO_{p})=(0,0,1)$ by \eqref{eq:HRR}, so we get $r=0$; 
similarly, by letting $P=\OO_{\Sigma}$ one shows $s=0$,
while by plugging $P = L \in \Pic(\Sigma)$ in the formula~\eqref{eq:Mukai-pairing}
one gets $D\cdot\pi^{*}L=0$, for all $L$. 
This means $D \in \Lambda^{s}$ by \Cref{lemma:Cl-Pic}\ref{item:Pic}. 
Conversely, every $P$ perfect has
$$\ch_{1}(L\pi^{*}P)=\pi^{*}c_{1}(P) \in \Lambda^{\perp}\,,$$ 
so $\chi(L\pi^{*}P,(0,D,0)) = -\pi^{*}c_{1}(P)\cdot D=0$, for any $D\in\Lambda^{s}$
and the claim follows.
\end{proof}
\end{prop}

As a consequence, we see that the isomorphism~\eqref{eq:Knum(S)-iso}
descends to an isomorphism
\begin{equation*}
    \Knum(\Sigma)\simeq\Z\oplus\NS(S)/\Lambda^{s}\oplus\Z
    \simeq\Z\oplus\Cl(\Sigma)/\mathrm{tors}\oplus\Z\,.
\end{equation*}

Notice that, since $\Sigma$ is normal, one has an isomorphism 
$\Cl(\Sigma) \simeq \Pic(\Sigma_{\reg})$, 
thus for any sheaf $F \in \Coh(\Sigma)$ one can define its \emph{first Chern class} as
\begin{equation*}
	c_{1}(F) := c_{1}(F|_{\Sigma_{\reg}})\,,
\end{equation*}
and denote by $[c_{1}(F)]$ its class modulo torsion in $\Cl(\Sigma)$.
In light of \Cref{prop:Knum}, one defines the \emph{Mukai vector} 
of a sheaf on $\Sigma$ as
\begin{equation*}
	v(F):= (\rk(F), [c_{1}(F)], \chi(\Sigma,F)-\rk(F) ) \in
	\Halg(\Sigma,\Z) := \Z \oplus \Cl(\Sigma)/\mathrm{tors} \oplus \Z.
\end{equation*}
After extending $v$ additively to $D^{b}(\Sigma)$, 
it descends to an isomorphism 
$v : \Knum(\Sigma) \simeq \Halg(\Sigma,\Z)$.
Notice that a Cartier class is determined by its numerical class:
since $\Pic(\Sigma)\simeq\Lambda^{\perp}$ is torsion-free,
one has $\Pic(\Sigma)\cap\Cl(\Sigma)_{\mathrm{tors}}=0$ in $\Cl(\Sigma)$.

Finally, we can relate the two Mukai lattices via $\pi$ by defining 
\begin{align*}
	\pi_{*} : \Halg(S,\Z) \longrightarrow \Halg(\Sigma,\Z)\,, \quad &\pi_{*}(r,D,a):=(r,[\pi_{*}D],a)\,,\\
	\pi^{*} : \Z \oplus \Pic(\Sigma) \oplus \Z \to \Halg(S,\Z)\,, \quad &\pi^{*}(r,c,a):=(r,\pi^{*}c,a)\,,
\end{align*} 
so that $\pi_{*}\pi^{*}v=v$. Since $\chi(\OO_{\Sigma})=\chi(\OO_{S})=2$, 
note that $v(\OO_{\Sigma})=(1,0,1)$.

\begin{rmk}\label{rmk:pairing-Sigma}
Mimicking \eqref{eq:Mukai-pairing}, one can define a $\Q$-valued pairing on $\Halg(\Sigma,\Z)$ via Mumford's intersection product by the formula
	\begin{equation*}
		\langle (r,c,a),(r',c',a') \rangle:=c\cdot c'-ra'-r'a.
	\end{equation*}
Since torsion classes are numerically trivial,
this pairing factors through $\Knum(\Sigma)$.
Moreover, if $v, w \in \Halg(\Sigma,\Z)$ 
both have $\ch_{1}(v)$ and $\ch_{1}(w)$ Cartier, 
then
\begin{equation*}
    \langle v,v'\rangle=\langle\pi^{*}v,\pi^{*}v'\rangle\,.
\end{equation*}
Whenever we compute the pairing
between the Mukai vectors of two bounded complexes,
as soon as one of the objects is perfect, Riemann--Roch formula holds: 
this means that, if $P\in\Perf(\Sigma)$ and $F\in\Coh(\Sigma)$, 
after picking any $E\in D^{b}(S)$ with $R\pi_{*}E\simeq F$,
adjunction and \eqref{eq:HRR} give
	\begin{equation*}
		\chi(P,F)=\chi(L\pi^{*}P,E)=-\langle\pi^{*}v(P),v(E)\rangle=-\langle v(P),v(F)\rangle,
	\end{equation*}
where the last equality exploits $\pi^{*}c_{1}(P)\in\Lambda^{\perp}$ and
\Cref{lemma:Cl-Pic}\ref{item:Mumford}. 
In general, the Euler pairing $\chi(G,F)$ is not defined if both $F$ and $G$ are non-perfect: 
for instance, if $x\in\Sing(\Sigma)$, then
$\Ext^{i}(\OO_{x},\OO_{x})\neq0$ for all $i\ge0$, since $\OO_{\Sigma,x}$ is not regular.
\end{rmk}


\begin{rmk}\label{rmk:cartier-c1}
If $F \in \Coh(\Sigma)$ is perfect, then $c_{1}(F)$ is the class of a Cartier divisor. 
Indeed, if $\FF^{\bullet}\to F$ is a finite length resolution by locally free sheaves, 
the determinant $\det F:=\bigotimes_{i}(\det\FF^{i})^{(-1)^{i}}$ is a line bundle, 
whose restriction to $\Sigma_{\reg}$ has first Chern class $c_{1}(F|_{\Sigma_{\reg}})$. 
Hence a sheaf whose first Chern class is not Cartier
is not perfect.
\end{rmk}

\section{Singular symplectic varieties}\label{sec:PSV}

To conclude the preliminaries, in this section we 
recall the definition of \emph{primitive symplectic varieties}.
Before doing that, we need to introduce yet another kind of singularities.

\begin{df}[{\cite[Def.~1.1]{Bea00}}]\label{df:symplectic-sing}
A normal variety (or normal complex space) $X$ has \emph{symplectic singularities} if
its smooth locus $X_{\reg}$ carries a holomorphic symplectic form $\sigma$ such that, for
some (equivalently, any) resolution of singularities $f : Y\to X$, the form
$f^{*}\sigma$ extends to a holomorphic $2$-form on $Y$.
\end{df}

By a theorem of Beauville, symplectic singularities are rational Gorenstein \cite[Prop.~1.3]{Bea00}.

\begin{df}[{\cite[\S3]{BL22}}]\label{df:PSV}
A \emph{primitive symplectic variety} (PSV) is a normal compact K\"ahler space $X$ such that
\begin{enumerate}[label=(\alph*)]
\item $H^{1}(X,\OO_{X})=0$;
\item \label{item:symplectic-singularity}
$X$ has symplectic singularities, with symplectic form $\sigma$ on $X_{\reg}$;
\item $H^{0}(X_{\reg},\Omega^{2}_{X_{\reg}})=\C\sigma$.
\end{enumerate}
\end{df}

This notion is a nice generalisation, 
for it carries a rich algebraic structure as in the smooth setting \cite{BL22}: 
the torsion-free part of $H^{2}(X,\Z)$ carries a non-degenerate quadratic form,
and local and global Torelli theorems hold, as for irreducible holomorphic symplectic
manifolds; see also \cite{Nam01,Per20}. 
To prove a variety is a PSV, we use the following criterion.

\begin{lemma}\label{lemma:PSV-contraction}
Let $Y$ be an irreducible holomorphic symplectic manifold, 
$X$ a normal projective variety and $f :Y\to X$ a proper birational morphism. 
Then $X$ is a primitive symplectic variety and $f$ is a symplectic resolution.
\begin{proof}
	Let $\sigma_{Y}$ be the symplectic form on $Y$. 
	By Zariski's Main Theorem, there is an open subset $U\subset X_{\reg}$, 
	with complement of codimension at least $2$ in $X$, 
	over which $f$ restricts to an isomorphism. 
	Then, via this isomorphism, $\sigma_{Y}$ defines a closed $2$-form on $U$,
	which extends to a $2$-form $\sigma$ on the whole $X_{\reg}$ by Hartogs' theorem. 
	Then $\sigma^{\wedge\dim X/2}$ is a section of $\omega_{X_{\reg}}$ which does not vanish on $U$.
	Moreover, it is nowhere degenerate, because its zero locus is a divisor contained in 
	$X_{\reg} \setminus U$, hence empty for dimension reasons. 
	Thus, $\sigma$ is symplectic on $X_{\reg}$, and $f^{*}\sigma=\sigma_{Y}$ extends to $Y$:
	 $X$ has symplectic singularities and $f$ is a symplectic resolution. 
	 By \cite[Prop. {1.3}]{Bea00} $X$ has rational singularities,
	 so \cite[Cor. {1.8}]{KS21} ensures both $H^{1}(X,\OO_{X})=H^{1}(Y,\OO_{Y})=0$
	 and
     \begin{equation*}
         \dim H^{0}(X_{\reg},\Omega^{2}_{X_\reg}) = \dim H^{0}(Y,\Omega_{Y}^{2}) = 1\,,
     \end{equation*}
     thus $X$ is a PSV.
\end{proof}
\end{lemma}

In this paper, we aim to study moduli of sheaves on two-dimensional PSVs, which we will call
\emph{primitive symplectic surfaces} (PSS): 
they can be thought of as singular analogues of K3 surfaces. 
A normal compact K\"ahler surface is symplectic if and only if it is a
compact K\"ahler holomorphic symplectic orbifold, 
with finitely many ADE singularities \cite[Rmk.~1.7]{GPP26}. 
In fact, more is true.

\begin{thm}[{\cite[Thm.~1.8(1)]{GPP26}}]\label{thm:PSS}
Let $\Sigma$ be a normal compact K\"ahler surface whose smooth locus carries a holomorphic
symplectic form. Then $\Sigma$ is a PSS if and only if its minimal resolution $S$ is a
K3 surface and $\pi\colon S\to\Sigma$ is the contraction of an ADE configuration of smooth
rational curves.
\end{thm}

\begin{rmk}\label{rmk:GPP}
	In \cite{GPP26}, Garbagnati, Penegini and Perego obtain a 
	complete classification of singular symplectic surfaces:
    there are exactly $5836$ ADE configurations of rational curves on K3 surfaces whose
	contraction is a singular PSS \cite[Thm.~1.9]{GPP26}; 
	each of them determines one or more locally trivial deformation families of PSS.
\end{rmk}

Note that a PSS need not be projective, yet we will always assume $\Sigma$ projective.

\section{Perverse coherent sheaves}\label{sec:Per}

As often in the singular setting, one hopes to understand a singular variety through a
convenient resolution. If the resolution has fibres of dimension at most one, the category
$\Coh(\Sigma)$ can be recovered from the resolution in terms of \emph{perverse coherent
sheaves}, as observed by Bridgeland~\cite{Bri02} and Van den Bergh~\cite{VdB04}.
Throughout this section, $\Sigma$ is a normal quasi-projective surface with rational
singularities and $\pi\colon S\to\Sigma$ is its minimal resolution.

\begin{df}\label{df:Per}
Consider the full subcategories of $\Coh(S)$ defined as
\begin{align*}
	\TT &:= \big\{ T \in \Coh(S) \, \big|\, R^{1}\pi_{*}T=0 \text{ and } \Hom(T,K)=0\,, 
	\text{for all } K \in \Coh(S) \text{ s.t. }  R\pi_{*}K=0 \big \},\\
	\FF&:=\big\{ G \in \Coh(S) \, \big| \,\pi_{*}G=0 \big\}\,.
\end{align*}
The pair $(\TT,\FF)$ is a torsion pair in $\Coh(S)$ \cite[\S 3]{Bri02},
and the category of \emph{perverse coherent sheaves} is the corresponding tilt
\begin{equation*}
\Per(\pi):=\big\{E\in D^{b}(S)\ \big|\ \HH^{-1}(E)\in\FF,\ \HH^{0}(E)\in\TT,\
\HH^{i}(E)=0\ \text{for } i\neq-1,0\big\}\,.
\end{equation*}
\end{df}

In the notation of Bridgeland, $\Per(\pi)$ is the category ${}^{-1}\Per(S/\Sigma)$,
while in the notation of Yoshioka \cite[\S~{1.1}]{Yos15} it is denoted as 
$\Per(S/\Sigma, \mathbf{b}_{1}, \dots, \mathbf{b}_{k})$, 
with each $\mathbf{b}_{j} = (-1, \dots, -1)$; in other words,
it is the category of perverse coherent sheaves 
whose irreducible objects supported on the exceptional curves are exactly
the $\OO_{C}(-1)[1]$, with $C$ irreducible exceptional curve. 
It is the heart of the bounded $t$-structure
\begin{equation*}
	D_{P}^{\le0}=\{E\in D^{\le0}(S)\mid\HH^{0}(E)\in\TT\},\qquad
	D_{P}^{\ge0}=\{E\in D^{\ge-1}(S)\mid\HH^{-1}(E)\in\FF\},
\end{equation*}
whose cohomology functors we denote by $\HH^{p}_{P}:=\HH^{0}_{P}\circ[p]\colon
D^{b}(S)\to\Per(\pi)$, the \emph{perverse cohomology functors}. Every $E\in\Per(\pi)$
sits in a short exact sequence in $\Per(\pi)$
\begin{equation}\label{eq:Per-ses}
0\longrightarrow\HH^{-1}(E)[1]\longrightarrow E\longrightarrow\HH^{0}(E)\longrightarrow0.
\end{equation}
The following result is a useful characterisation of perverse coherent sheaves.

\begin{lemma}[{\cite[Lemma~3.2]{Bri02}}]\label{lemma:per-criterion}
An object $E\in D^{b}(S)$ is a perverse coherent sheaf if and only if
\begin{enumerate}[label=(\alph*)]
\item \label{item:per-a} $\HH^{p}(E)=0$ for $p\neq-1,0$;
\item \label{item:per-b} $\pi_{*}\HH^{-1}(E)=0$ and $R^{1}\pi_{*}\HH^{0}(E)=0$;
\item \label{item:per-c} for every $K\in\Coh(S)$ such that $R\pi_{*}K=0$, 
	it holds $\Hom(\HH^{0}(E),K)=0$. 
\end{enumerate}
\end{lemma}

\begin{ex}\label{ex:points}
For every closed point $p \in S$, the skyscraper sheaf $\OO_{p}$ is a perverse coherent
sheaf which lies in $\TT$.
\end{ex}

\begin{ex}\label{ex:OC}
	Let $C\subset S$ be an irreducible exceptional curve. 
	Since $\OO_{C}(-1)$ is supported on a fibre of $\pi$, 
	then $R\pi_{*}\OO_{C}(-1)$ is the skyscraper complex
	$R\Gamma(\bP^{1},\OO_{\bP^{1}}(-1))=0$ supported at $\pi(C)$. 
	Hence $\OO_{C}(-1) \in \FF$, but it is not an object in $\Per(\pi)$ 
	because $\Hom(\OO_{C}(-1),\OO_{C}(-1)) \ne 0$. 
	Yet,
	\begin{equation*}
		T_{C}:=\OO_{C}(-1)[1] \in \Per(\pi)\,.
	\end{equation*}
	In fact, all such objects generate the null subcategory $\ker R\pi_{*}$, 
    by the next Proposition.
	Notice the object $T_{C}$ is spherical in $D^{b}(S)$, 
    when $S$ is a K3 surface.
\end{ex}

\begin{prop}[{\cite[Lemma~3.17]{Cho25}}]\label{prop:ker}
	Assume that $\Sigma$ has ADE singularities. 
	Then every $K\in\Coh(S)$ with $R\pi_{*}K=0$ is an
	iterated extension of sheaves $\OO_{C}(-1)$, 
	with $C$ irreducible exceptional curves.
\end{prop}

For a coherent sheaf $E$ on $S$, the condition $\pi_{*}E=0$ forces $E$ 
to be supported on $\Exc(\pi)$, since $\pi$ is an isomorphism on its complement.
Let us understand a little more also the first direct images.

\begin{lemma}\label{lemma:R1-supp}
	For every $E \in \Coh(S)$, the sheaf $R^{1}\pi_{*}E$
	is supported on $\Sing(\Sigma)$.
	\begin{proof}
	Since for $x \in \Sigma \setminus \Sing(\Sigma)$ the fibre $\pi^{-1}(x)=\{s\}$ is just a point,
	then it is enough to notice 
	\begin{equation*}
		(R^{1}\pi_{*}E)_{x} = 
		\varinjlim_{U \ni x} H^{1}(\pi^{-1}(U), E\vert_{\pi^{-1}(U)})
		= \varinjlim_{V \ni s} H^{1}(V, E\vert_{V}) =0\,,
	\end{equation*}
	where the vanishing can be deduced by taking $V \ni s$ affine.
	\end{proof}
\end{lemma}

		\begin{lemma}\label{lemma:R1-zero}
			For every $F \in \Coh(\Sigma)$, one has $R^{1}\pi_{*}\pi^{*}F=0$.
			\begin{proof}
				Since $\pi^{*}F = \HH^{0}(L\pi^{*}F)$, in $D^{-}(S)$ we have
				the exact triangle
				\begin{equation*}
					B \longrightarrow L\pi^{*}F \longrightarrow 
					\pi^{*}F \overset{+1}{\longrightarrow}\,,
				\end{equation*}
				where we set $B := L^{\le -1}\pi^{*}F$ for the truncation.
				As $\Sigma$ has rational singularities,
				after pushing forward along $\pi$ one obtains the exact triangle
				\begin{equation*}
					R\pi_{*}B \longrightarrow F \longrightarrow 
					R\pi_{*}\pi^{*}F \overset{+1}{\longrightarrow}\,,
				\end{equation*}
				hence by \Cref{lemma:R1-supp} follows 
				$R^{1}\pi_{*}\pi^{*}F \simeq \HH^{2}(R\pi_{*}B)$.
				Then it is enough to show the latter vanishes,
				which can be computed by the spectral sequence \eqref{eq:ss}.
				Indeed, as $B$ is concentrated in negative degrees,
				\eqref{eq:ss} reads $R^{p}\pi_{*}(\HH^{2-p}B) \implies \HH^{2}(R\pi_{*}B)$,
				with $p>2$, and hence $R^{p}\pi_{*}(\HH^{2-p}B)=0$
				because $\pi$ has fibres
				of dimension $1$ at most.
			\end{proof}
		\end{lemma}

\begin{ex}\label{ex:pullback-in-T}
	For every $F\in\Coh(\Sigma)$, the sheaf $\pi^{*}F$ lies in $\Per(\pi)$, and in fact in $\TT$.
	Indeed $R^{1}\pi_{*}\pi^{*}F=0$ by \Cref{lemma:R1-zero}, 
	and if $R\pi_{*}K=0$, then $\Hom(\pi^{*}F,K)=\Hom(F,\pi_{*}K)=0$ by adjunction. 
	For instance, by \Cref{prop:ADE-resolution}\ref{item:ADE-fibre}, 
	for $x \in \Sing(\Sigma)$ an ADE singularity,
	\begin{equation*}
		\pi^{*}\OO_{x}=\OO_{S}/\mathfrak{m}_{x}\OO_{S}=\OO_{Z_{x}}\in\Per(\pi).
	\end{equation*}
\end{ex}

\begin{prop}\label{prop:exact}
The derived pushforward restricts to an exact functor of abelian categories
\begin{equation*}
R\pi_{*}\colon\Per(\pi)\longrightarrow\Coh(\Sigma).
\end{equation*}
\begin{proof}
From the spectral sequence \eqref{eq:ss}, 
we deduce the exact sequence in $\Coh(\Sigma)$
\begin{equation*}
	 0 \longrightarrow R^{1}\pi_{*}\HH^{-1}(E)
	 \longrightarrow \HH^{0}(R\pi_{*}E)
	 \longrightarrow \pi_{*}\HH^{0}(E)\longrightarrow 0
\end{equation*}
and isomorphisms
\begin{equation*}
\HH^{-1}(R\pi_{*}E)\simeq\pi_{*}\HH^{-1}(E)\,,
\quad \HH^{1}(R\pi_{*}E)\simeq R^{1}\pi_{*}\HH^{0}(E)\,.
\end{equation*}
By \Cref{lemma:per-criterion}\ref{item:per-b} the latter two vanish, so $R\pi_{*}E$ is a sheaf.
Exactness follows from the long exact cohomology sequence of a triangle (see also
\cite[\S3]{Bri02}).
\end{proof}
\end{prop}

\begin{prop}\label{prop:gen-flat}
    The abelian category $\Per(\pi)$ is Noetherian and satisfies generic flatness.
    \begin{proof}
        By \cite[\S~{3.3}]{VdB04}, there exist a coherent $\OO_{\Sigma}$-algebra $A$ and a Morita equivalence $\Per(\pi) \simeq \Coh_{A}(\Sigma)$,
        where the latter denotes the category of coherent $A$-modules over $\Sigma$,
        which is Noetherian. To prove generic flatness we need to show that,
        for any smooth projective variety $T$ and $L \in \Pic(T)$ ample,
        given an object $\EE$ in the category
        \begin{equation*}
            \Per(\pi)_{T} := \{ \mathfrak{X} \in D^{b}(S \times T) \,|\, R(\operatorname{pr}_{S})_{*}(\mathfrak{X} \otimes \operatorname{pr}_{T}^{*} L^{n}) \in \Per(\pi)\, \text{ for all } n \gg 1 \}\,,
        \end{equation*}
        there exists an open subscheme $U \subset T$ for which 
        $\EE_{t} := \EE\vert_{S \times \{t\}} \in \Per(\pi)$,
        for all $t \in U$. First, consider $n$ large enough so that
        $R(\operatorname{pr}_{S})_{*}(\EE \otimes \operatorname{pr}_{T}^{*} L^{n}) \in \Per(\pi)$;
        moreover, by Serre's vanishing, the second page of the spectral sequence
        \begin{equation*}
            E_{2}^{p,q} := R^{q}(\operatorname{pr}_{S})_{*}(\HH^{p}(\EE) \otimes \operatorname{pr}_{T}^{*} L^{n})
            \implies R^{p+q}(\operatorname{pr}_{S})_{*}(\EE \otimes \operatorname{pr}_{T}^{*} L^{n})
        \end{equation*}
        is concentrated in the row $q=0$, hence we deduce $\HH^{p}(\EE) = 0$
        for $p \ne 0, -1$, which is condition \Cref{lemma:per-criterion}\ref{item:per-a}. 
        Now, by \cite[Prop.~{3.5.3}]{AP06} we know that there exists
        a dense subset $Z \subset T$ for which $t \in Z$ implies 
        $\EE_{t} \in \Per(\pi)$. On the other hand,
        generic flatness \cite[Tag~{0529}]{Stacks},
        ensures there exists an open subscheme $U \subset T$ so that both 
        $\HH^{0}(\EE)\vert_{S \times U}$ and $\HH^{-1}(\EE)\vert_{S \times U}$ 
        are flat over $U$; hence, there are natural isomorphisms
        \begin{equation*}
            \HH^{p}(\EE_{t}) \simeq \HH^{p}(\EE)_{t}\,, \text{ for every } t \in U\,.
        \end{equation*}
        We are then left to show that there is an open subset $U' \subset U$
        for which $\HH^{0}(\EE)_{t}$ and $\HH^{-1}(\EE)_{t}$ satisfy 
        conditions \ref{item:per-b} and~\ref{item:per-c} of \Cref{lemma:per-criterion}, for all $t \in U'$.
        As $Z$ is dense, it is sufficient to notice that both
        \ref{item:per-b} and~\ref{item:per-c}
        are open conditions, for they are defined by
        \begin{equation*}
            \begin{cases}
                \pi_{*}\HH^{-1}(\EE)_{t} = 0\,, \\
                R^{1}\pi_{*}\HH^{0}(\EE)_{t} = 0\,, \\
                \Hom(\HH^{0}(\EE)_{t}, \OO_{C}(-1)) = 0\,,  \text{ for all irreducible } C \subset \Exc(\pi)\,,
            \end{cases}
        \end{equation*}
        and the claim follows from upper semicontinuity
        of cohomology. Thus, we conclude $\Per(\pi)$ satisfies generic flatness.
    \end{proof}
\end{prop}

		\begin{lemma}\label{lemma:adjoint}
			The pushforward $R\pi_{*}$ has a left adjoint 
			$\HH^{0}_{P} \circ L\pi^{*} : \Coh(\Sigma) \to \Per(\pi)$.
			\begin{proof}
				Recall that, at the level of bounded above derived categories,
				it holds the adjunction
				\begin{equation*}
					\Hom_{D^{-}(S)}(L\pi^{*}F, E) \simeq \Hom_{D^{-}(\Sigma)}(F, R\pi_{*}E)\,. 
				\end{equation*}
				The claim follows by noticing that, 
				if $\DD$ is a triangulated category
				and $\mathcal{A} \subset \DD$ is the heart of a bounded $t$-structure
				 $(\DD^{\le 0}, \DD^{ \ge 0})$,
				then the associated cohomology functor $\HH^{0}_{\mathcal{A}} : \DD \to \mathcal{A}$,
				when restricted to $\DD^{\le 0}$, 
				coincides with the truncation functor 
				$\HH^{0}_{\mathcal{A}} = \tau_{\mathcal{A}}^{\ge 0}$, 
				hence is the left adjoint to the inclusion $\mathcal{A} \subset \DD^{\le 0}$. 
				In other words,
				if $F \in \Coh(\Sigma)$ and $E \in \Per(\pi)$,
				then there is a chain of natural isomorphisms
				\begin{align*}
					\Hom_{\Sigma}(F,R\pi_{*}E) &\simeq \Hom_{\Sigma}(\HH^{0}(F),R\pi_{*}E) \\
					&\simeq \Hom_{D^{-}(\Sigma)}(F, R\pi_{*}E) \\
					&\simeq \Hom_{D^{-}(S)}(L\pi^{*}F, E) \\
					&\simeq \Hom_{\Per(\pi)}(\HH^{0}_{P}(L\pi^{*}F), E)\,.	\qedhere
				\end{align*}				 
			\end{proof}
		\end{lemma}

		\begin{prop}\label{prop:essentially-surj}
			The functor $R\pi_{*} : \Per(\pi) \longrightarrow \Coh(\Sigma)$ is essentially surjective. Moreover, any short exact sequence in $\Coh(\Sigma)$
			lifts to a short exact sequence in $\Per(\pi)$.
			\begin{proof}
				Consider a coherent sheaf $F \in \Coh(\Sigma)$.
				If we denote by $\tau_{P}$ the truncation functors 
				given by the $t$-structure which defines $\Per(\pi)$, 
				then in $D^{-}(S)$ there is an exact triangle
				\begin{equation*}
							\tau_{P}^{\le -1} L\pi^{*}F \longrightarrow 
							L\pi^{*}F \longrightarrow \tau_{P}^{ \ge 0}(L\pi^{*}F) 
							\overset{+1}{\longrightarrow}\,.
				\end{equation*}
				Notice that $L\pi^{*}F$ is concentrated in non-positive degrees,
				hence $\tau_{P}^{ \ge 0}(L\pi^{*}F) \simeq \HH^{0}_{P}(L\pi^{*}F)$
				and after pushing forward one obtains the exact triangle in $D(\Sigma)$
				\begin{equation*}
							R\pi_{*}\left( \tau_{P}^{\le -1} L\pi^{*}F \right) \longrightarrow 
							F \longrightarrow 
							R\pi_{*}\left( \HH^{0}_{P}(L\pi^{*}F) \right)
							\overset{+1}{\longrightarrow}\,.
				\end{equation*}
				Since $R\pi_{*}$ is $t$-exact with respect to the perverse $t$-structure on $S$
				and the canonical $t$-structure on $\Sigma$, then one notices 
				\begin{equation*}
					R\pi_{*}\left( \tau_{P}^{\le -1} L\pi^{*}F \right)
					\simeq \tau^{\le -1} \left( R\pi_{*} L\pi^{*}F \right) 
					\simeq \tau^{\le -1} \left(F \right) = 0
				\end{equation*}
				because $F$ is a sheaf. Thus, one concludes 
				$R\pi_{*}\left( \HH^{0}_{P}(L\pi^{*}F) \right) \simeq F$.
				
				Consider now a subsheaf $G \subset F$ on $\Sigma$
				and let $E \in \Per(\pi)$ such that $R\pi_{*}E = F$;
				by adjunction, there is a map $g : \HH_{P}^{0}(L\pi^{*}(G)) \to E$.
				Then the image $\wt{G} := \mathrm{im}g$ is a subobject of $E$ that lifts $G$:
				indeed, by exactness of the pushforward,
				$R\pi_{*}\wt{G} \subset F$ is a subsheaf that contains 
				$G = R\pi_{*}(\HH^{0}_{P}L\pi^{*}(G))$, but then by surjectivity onto the image
				one concludes $G \simeq R\pi_{*}\wt{G}$.
			\end{proof}
		\end{prop}

By \Cref{prop:exact,prop:essentially-surj} and \Cref{lemma:adjoint}, 
it follows that $R\pi_{*}$ induces an equivalence \cite[Ch.~III]{Gab62} 
between $\Coh(\Sigma)$ and the Serre quotient of $\Per(\pi)$
\begin{equation*}
	\Per(\pi)/\ker R\pi_{*} \simeq \Coh(\Sigma)\,.
\end{equation*}
For this reason, in order to recover all information
about sheaves on $\Coh(\Sigma)$, we need to understand $\ker R\pi_{*}$.
We conclude the section by characterising those objects 
$N \in \Per(\pi)$ such that $R\pi_{*}N=0$; we will
also refer to them as  \emph{null objects}.

\begin{df}
An object $E$ of an abelian category is \emph{minimal}\footnote{Such objects are usually
called \emph{simple}; we avoid this name to prevent confusion with simple sheaves, i.e.\
sheaves $F$ with $\End(F)=\C$.} if its only subobjects are $0$ and $E$.
\end{df}

\begin{prop}[{\cite[Prop.~3.5.7]{VdB04}, \cite[Prop.~1.2.23]{Yos13}}]\label{prop:minimal}
Assume that $\Sigma$ has ADE singularities. The minimal objects of $\Per(\pi)$ are:
\begin{enumerate}
\item the skyscraper sheaves $\OO_{q}$, for $q\in S\setminus\Exc(\pi)$;
\item the objects $T_{C}$, for $C\subset\Exc(\pi)$ an irreducible curve;
\item the sheaves $\OO_{Z_{x}}=\pi^{*}\OO_{x}$, for $x\in\Sing(\Sigma)$.
\end{enumerate}
\end{prop}

\begin{ex}
	If $x \in \Sing(\Sigma)$ and $p \in \pi^{-1}(x)$, 
	then $\OO_{p}$ is minimal in $\Coh(S)$, but is not minimal in $\Per(\pi)$:
	indeed, if the fundamental cycle at $x$ is $Z_{x}=\sum_{i}a_{i}C^{x}_{i}$,
	then the identity
	\begin{equation*}
		v(\OO_{p}) = (0,0,1) = v(\OO_{Z_{x}}) + \sum_{i} a_{i}\,v(T_{C^{x}_{i}})
	\end{equation*}
	shows that $\OO_{p}$ has a filtration with irreducible factors 
	$\OO_{Z_{x}}$ and $T_{C^{x}_{i}}$, with multiplicity $a_{i}$.
\end{ex}

\begin{lemma}\label{lemma:null}
Assume that $\Sigma$ has ADE singularities.
	\begin{enumerate}
	\item \label{item:null-shape}
		An $N\in\Per(\pi)$ is null if and only if $N\simeq K[1]$, 
		with $K\in\Coh(S)$ and $R\pi_{*}K=0$.
	\item \label{item:null-hom}
		If $N$ is null and $G \in \Coh(S)$, then $\Hom(N,G)=0$.
	\item \label{item:null-length}
		Null objects form a Serre subcategory of $\Per(\pi)$, 
		whose objects have finite length and irreducible factors of the form $T_{C}$. 
\end{enumerate}
\begin{proof}
	To prove the equivalence in \ref{item:null-shape}, 
	apply $R\pi_{*}$ to the canonical decomposition \eqref{eq:Per-ses},
	so that by the very definition of $\Per(\pi)$ one obtains a short exact sequence
		\begin{equation*}
			0 \longrightarrow R^{1}\pi_{*}\HH^{-1}(N) 
			\longrightarrow R\pi_{*}N 
			\longrightarrow\pi_{*}\HH^{0}(N)
			\longrightarrow 0\,,
		\end{equation*}	
	so if $N$ is null, then $\pi_{*}\HH^{0}(N)=0$ and hence $\HH^{0}(N)$ is null as well; 
	by the definition of $\TT$, necessarily $\HH^{0}(N)=0$. 
	Hence $N=K[1]$ with $K=\HH^{-1}(N)$ and $R\pi_{*}K=0$; the converse is clear. Then \ref{item:null-hom} follows easily from $\Hom(K[1],G)=\Ext^{-1}(K,G)=0$.
	
	Since by \Cref{prop:exact} the functor $R\pi_{*}$ is exact on $\Per(\pi)$, 
	then $\ker R\pi_{*}$ is a Serre subcategory. 
	By \Cref{prop:ker}, $K$ has a filtration in $\Coh(S)$,
	whose factors are of the form $\OO_{C}(-1)$, 
	which all belong to $\FF$; 
	shifting by one gives a filtration of $K[1]$ in $\Per(\pi)$ with factors $T_{C}$. 
	Each $T_{C}$ is a minimal object of $\Per(\pi)$,
	so in particular it is irreducible, proving \ref{item:null-length}.
\end{proof}
\end{lemma}

\section{Stability}\label{sec:stability}

Our goal is to construct moduli spaces of perverse coherent sheaves on 
$S$ and to relate them to moduli spaces of sheaves on $\Sigma$. 
To this end, we need a notion of stability for objects of $\Per(\pi)$, 
such that the relevant families are bounded and admit moduli spaces.
From now on, $\Sigma$ is a projective PSS and $S$ is a K3 surface.

\subsection{Hilbert polynomials}
Let $H$ be an ample Cartier divisor on a projective scheme $X$. The \emph{Hilbert polynomial}
of $E\in\Coh(X)$ is 
$$P_{H}(E,n):=\chi(X,E\otimes\OO_{X}(nH))\,.$$
A sheaf $E \in \Coh(X)$ is \emph{$d$-dimensional} if $P_{H}(E,n)$ has degree $d$;
we will denote by $\lambda_{d}(E)$ the degree $d$ coefficient of $P_{H}(E,n)$.

\begin{df}\label{df:Gieseker}
	A $d$-dimensional sheaf $E \in \Coh(X)$ is called \emph{Gieseker $H$-semistable} if,
	for every non-trivial subsheaf $0 \ne F \subsetneq E$, one has
	\begin{equation*}
		\lambda_{d}(E)P_{H}(F,n) \le \lambda_{d}(F)P_{H}(E,n)\,, \quad \text{for } n \gg 0\,.
	\end{equation*}
	If the inequality is strict for all subsheaves,
	we say $E$ is \emph{Gieseker $H$-stable}.
\end{df}

On a projective K3 surface $S$, since \eqref{eq:HRR} reads
\begin{equation*}
	\chi(E,F)=\rk(E)\big(\chi(F)-\rk(F)\big)+\rk(F)\big(\chi(E)-\rk(E)\big)-\ch_{1}(E)\cdot \ch_{1}(F)\,,
\end{equation*}
then for an ample divisor $H$ on $S$, one can write the polynomial more explicitly as
\begin{equation*}
	P_{H}(E,n) =
	\rk(E)\frac{H^{2}}{2} \, n^{2} 
	+ ( \ch_{1}(E) \cdot H ) \,n+\chi(S,E)\,.
\end{equation*}
Both expressions depend only on Mukai vectors, 
hence it makes sense to compute Hilbert polynomials for every object of $D^{b}(S)$, 
in particular for perverse coherent sheaves.

Since the pushforward is an isomorphism over $\Sigma_{\reg}$, 
for $E\in \Per(\pi)$ one has
\begin{equation*}
	\rk(R\pi_{*}E) = \ch_{0}(E)\,, \quad \text{ and } \quad 
	c_{1}(R\pi_{*}E)=\pi_{*}\ch_{1}(E)\,.
\end{equation*}
In particular, if we fix $H \in \Pic(\Sigma)$ ample, then projection formula yields
\begin{equation*}
	c_{1}(R\pi_{*}E)\cdot H = \ch_{1}(E) \cdot \pi^{*}H\,,
\end{equation*}
and from the Leray spectral sequence one deduces $\chi(\Sigma,R\pi_{*}E)=\chi(S,E)$. 
It follows that $v(R\pi_{*}E)=\pi_{*}v(E)$ and hence one can compute 
the Hilbert polynomial on $\Sigma$ as

\begin{equation}\label{eq:Hilbert-Sigma}
    \begin{split}
	P_{H}(R\pi_{*}E,n) 
	&= \chi(S,E\otimes\OO_{S}(n\pi^{*}H)) \\
	&= \rk(\HH^{0}(E))\frac{H^{2}}{2}\,n^{2} 
	+ (c_{1}(R\pi_{*}E) \cdot H )\,n
	+ \chi(\Sigma,R\pi_{*}E)\,.
    \end{split}
\end{equation}
Since every $F \in \Coh(\Sigma)$ is of the form $R\pi_{*}E$ (see \Cref{prop:essentially-surj}), 
the Hilbert polynomial of any coherent sheaf on $\Sigma$ 
is determined by $(\rk,c_{1},\chi)$, 
where $c_{1}\cdot H$ stands for the Mumford intersection number, 
exactly as in the smooth case. 
For reflexive sheaves, this is also a consequence of 
Langer's Riemann--Roch formula on normal surfaces \cite{Lan00}, 
which involves local correction terms at the singular points.

\subsection{Twisted stability on $\Per(\pi)$}
As already noticed in \eqref{eq:Hilbert-Sigma},
it might be useful to compare Hilbert polynomials on $\Sigma$ with more general ones on $S$, 
for instance by considering a nef divisor ($\pi^{*}H$ in the formula).
Let $D$ be a big and nef divisor on $S$ and $\alpha\in\Knum(S)\otimes\Q$, 
with Mukai vector $v(\alpha)=(\alpha_{0},\alpha_{1},\alpha_{2})$. 
The \emph{$\alpha$-twisted Hilbert polynomial} of $E\in D^{b}(S)$ is
\begin{equation*}
	P_{D}^{\alpha}(E,n) :=
	\chi\big(\alpha, E \otimes \OO_{S}(nD) \big):=
	-\big\langle v(\alpha) , v(E)\,e^{nD}\big\rangle \in \Q[n].
\end{equation*}
Explicitly, if $v(E)=(r,c,a)$, then
\begin{equation}\label{eq:twisted-polynomial}
P_{D}^{\alpha}(E,n)=\alpha_{0}r\frac{D^{2}}{2}\,n^{2}
+((\alpha_{0}c-r\alpha_{1})\cdot D )\,n
+\alpha_{0}\chi(E)+(\alpha_{2}-\alpha_{0})r-c\cdot\alpha_{1}.
\end{equation}
For $\alpha=[\OO_{S}]$, that is $v(\alpha)=(1,0,1)$, one recovers $P_{D}(E,n)$
so we omit the twist from the notation.

\begin{df}\label{df:stability}
Let $\alpha\in\Knum(S)\otimes\Q$ with $\alpha_{0}>0$.
\begin{enumerate}
	\item An object $E\in\Per(\pi)$ is \emph{$d$-dimensional} 
	if $P^{\alpha}_{D}(E,n)$ has degree $d$; 
	in this case, we write $\lambda_{d}(E)$ for the coefficient of $n^{d}$
	and call it \emph{$\alpha$-rank} of $E$.
	
	\item An object $N \in \Per(\pi)$ with $P^{\alpha}_{D}(N,n) \equiv 0$ is
	called \emph{$\alpha$-massless}.
	
	\item A $d$-dimensional object $E\in\Per(\pi)$ is 
	\emph{$\alpha$-twisted Gieseker $D$-semistable} if, 
	for every non-zero subobject $F \subsetneq E$,
	\begin{equation}\label{eq:stability}
	\lambda_{d}(E)\,P_{D}^{\alpha}(F,n)\le\lambda_{d}(F)\,P_{D}^{\alpha}(E,n)\,, 
	\quad\text{for } n \gg 0\,,
	\end{equation}
	and \emph{$\alpha$-twisted Gieseker $D$-stable} 
	if the inequality is strict for every non-zero $F \subsetneq E$.
    An \emph{$\alpha$-twisted Gieseker $D$-polystable} object
    is a direct sum of stable objects.
\end{enumerate}
\end{df}

\begin{rmk}\label{rmk:rank-weighted}
This definition agrees with the one stated before \cite[Prop.~{1.2.6}]{HL10}.
The reason we avoid reduced Hilbert polynomials 
is that we want to deal with the objects in $\ker R\pi_{*}$, 
which are $\alpha$-massless for any twist $\alpha$ with 
$\ch_{1}(\alpha) \in \Lambda^{\perp}_{\Q}$, assuming $D=\pi^{*}H$. 
With convention \eqref{eq:stability}, 
a subobject $F$ of lower dimension destabilises $E$ 
if and only if $P^{\alpha}_{D}(F,n)>0$ for $n \gg 0$;
thus, massless subobjects or quotients never destabilise, 
but they prevent stability. In particular, 
whenever $\ch_{1}(\alpha) \in \Lambda^{\perp}_{\Q}$,
any object $ N \in \ker R\pi_{*}$ is $\alpha$-twisted semistable,
and it is stable if and only if it is minimal, i.e. $N = T_{C}$,
for some exceptional curve $C \subset S$.
\end{rmk}

We simply write \emph{Gieseker (semi)stable} 
when $\alpha$ and $D$ are clear from the context.
The condition \eqref{eq:stability} corresponds to Simpson's stability 
for modules over some sheaf of algebras (as in \cite[\S~{3.2}]{VdB04}), 
so one can show Harder--Narasimhan and Jordan--H\"older filtrations exist, 
with the usual proofs (see \cite[Lemma~{3.6}]{Tod13} or \cite[\S~{1.4}]{Yos15}).
Moreover, when $\alpha$ is (a positive multiple of) the class 
of a local projective generator of $\Per(\pi)$, 
every non-zero object of $\Per(\pi)$ has positive leading coefficient
(see \Cref{sec:moduli}).

\subsection{Comparison between stabilities}\label{subsec:compare}
Fix now an ample Cartier divisor $H$ on $\Sigma$ 
and a class $\beta \in K_{0}(\Perf(\Sigma)) \otimes \Q$
whose Mukai vector $v(\beta)=(\beta_{0},\beta_{1},\beta_{2})$ has
$\beta_{0}>0$ and $\beta_{1} \in \Pic(\Sigma)_{\Q}$.
For $G \in \Coh(\Sigma)$, 
we set $P^{\beta}_{H}(G,n) := \chi(\beta,G\otimes\OO_{\Sigma}(nH))$ and define
$\beta$-twisted Gieseker $H$-(semi)stability of sheaves on $\Sigma$ exactly as in
\Cref{df:stability}; for $\beta=[\OO_{\Sigma}]$ this is Gieseker $H$-(semi)stability. Set
\begin{equation}\label{eq:assumption-H}
D:=\pi^{*}H\,,
\quad \alpha := \pi^{*}\beta\,, 
\end{equation}
so that $v(\alpha)=(\beta_{0},\pi^{*}\beta_{1},\beta_{2})$.
For any $E \in D^{b}(S)$, adjunction yields the identity
\begin{equation}\label{eq:same-chi}
	P^{\alpha}_{\pi^{*}H}(E,n)
	= \chi\big(\beta,R\pi_{*}E\otimes\OO_{\Sigma}(nH)\big)
	= P^{\beta}_{H}(R\pi_{*}E,n)\,.
\end{equation}
In particular $\alpha_{1}=\pi^{*}\beta_{1}\in\Lambda^{\perp}_{\Q}$, which is necessary to compare the two notions of
stability on $S$ and on $\Sigma$: in this case, 
every null object $N \in \Per(\pi)$ is $\alpha$-massless, 
while the only sheaf on $\Sigma$ with null Hilbert polynomial is $0$.

\begin{prop}\label{prop:Gieseker-stab}
Let $E\in\Per(\pi)$ with $R\pi_{*}E \neq 0$, and set $D=\pi^{*}H$ and $\alpha=\pi^{*}\beta$.
\begin{enumerate}
\item \label{item:stab-a}
$E$ is $\alpha$-twisted semistable if and only if $R\pi_{*}E$ is $\beta$-twisted semistable.
\item \label{item:stab-b}
$E$ is $\alpha$-twisted stable if and only if $R\pi_{*}E$ is $\beta$-twisted stable and
\begin{equation*}
\Hom(T_{C},E)=\Hom(E,T_{C})=0\,,
\end{equation*}
for every irreducible exceptional curve $C$.
\end{enumerate}
\end{prop}

\begin{proof}
By \eqref{eq:same-chi}, $E$ and $R\pi_{*}E$ have the same Hilbert polynomials.
Now, every subobject $F\subset E$ gives rise to a subobject $R\pi_{*}F\subset R\pi_{*}E$ 
by exactness of $R\pi_{*}$ and conversely, 
every subsheaf $G \subset R\pi_{*}E$ is of the form $R\pi_{*}F$, 
for a subobject $F\subset E$ by \Cref{prop:essentially-surj},
hence the equivalence in \ref{item:stab-a} is clear.

If one assumes that $E$ is stable, 
since $R\pi_{*}E \ne 0$, then in particular there is no
non-zero map $T_{C} \to E$ or $E \to T_{C}$,
for otherwise they would be isomorphism by stability and minimality of the $T_{C}$.
Thus, any subobject $F \subsetneq E$ yields a proper subobject $R\pi_{*}F \subsetneq R\pi_{*}E$,
and one deduces the pushforward is stable.
Conversely, consider a subobject $0 \neq F \subsetneq E$. 
If $F$ were null, it would contain some $T_{C}$ (\Cref{lemma:null}\ref{item:null-length}), 
so $\Hom(T_{C},E) \neq 0$; moreover, 
if $R\pi_{*}F=R\pi_{*}E$, then $E/F \neq 0$ is null and admits a quotient
$T_{C}$, so $\Hom(E,T_{C}) \neq 0$. 
Hence, if one assumes the above vanishing, then $0 \neq R\pi_{*}F \subsetneq R\pi_{*}E$, 
the stability of $R\pi_{*}E$ implies the strict inequality in \eqref{eq:stability}.
\end{proof}

\begin{prop}\label{prop:stable-perf}
Let $E\in\Per(\pi)$ be $\alpha$-twisted stable with $\alpha=\pi^{*}\beta$, $\ch_{0}(E)>0$, 
and let $C\subset S$ be an irreducible exceptional curve. Then
\begin{equation*}
	R\Hom(T_{C},E) \simeq 
    \Hom(T_{C},E[1])[-1] \simeq
    \Hom(\OO_{C}(-1),E)[-1] \,,
\end{equation*}
and it has dimension $-\ch_{1}(E)\cdot C \ge 0$. Moreover, 
$R\pi_{*}E$ is perfect if and only if $\ch_{1}(E)\in\Lambda^{\perp}$.
\begin{proof}
Since $\Per(\pi)$ is the heart of a bounded $t$-structure, 
$\Hom(T_{C}, E[p])=0$ for $p \le -1$ and, by Serre duality on the K3 surface $S$,
we also deduce $\Hom(T_{C},E[p])\simeq\Hom(E,T_{C}[2-p])^{\vee}=0$ for $p \ge 3$. 
By stability and \Cref{prop:Gieseker-stab}\ref{item:stab-b} it follows that
\begin{equation*}
	\Hom(T_{C},E)=0\,, \quad \Hom(T_{C},E[2]) \simeq \Hom(E,T_{C})^{\vee}=0\,,
\end{equation*}
hence only $p=1$ survives.
Thus, by \eqref{eq:HRR} we compute
\begin{equation*}
\ext^{1}(E,T_{C})=-\chi(E,T_{C})=\langle v(E),v(T_{C})\rangle
=\langle v(E),(0,-C,0)\rangle=-\ch_{1}(E)\cdot C\,.
\end{equation*}
Notice that by \Cref{lemma:perf} the vanishing of all these terms is equivalent
to $R\pi_{*}E$ being perfect, from which one deduces the last claim.
\end{proof}
\end{prop}

As a consequence, if $E \in \Per(\pi)$ has $\ch_{0}(E)>0$ and $R\pi_{*}E$ is $\beta$-stable, 
then $E$ can be $\alpha$-stable only if $\ch_{1}(E)\cdot C \le 0$ for all exceptional curves $C$; 
if $\ch_{1}(E) \cdot C > 0$ for some $C$, then $\Hom(E,T_{C})\neq0$ or $\Hom(T_{C},E) \neq 0$
and $E$ is strictly semistable.


\begin{prop}\label{prop:stable-lift}
Let $F\in\Coh(\Sigma)$ be a torsion-free sheaf.
\begin{enumerate}
\item \label{item:lift-ses}
In $\Per(\pi)$, there is a short exact sequence 
\begin{equation*}
	0 \longrightarrow N_{F}
	\longrightarrow \HH^{0}_{P}(L\pi^{*}F)
	\longrightarrow \pi^{*}F \longrightarrow 0\,,
\end{equation*}
where $N_{F}$ is the maximal null subobject of $\HH^{0}_{P}(L\pi^{*}F)$ 
and $\pi_{*}\pi^{*}F\simeq F$.
\item \label{item:lift-stable}
    If $F$ is $\beta$-twisted stable,
	then $\pi^{*}F$ is the unique (up to isomorphism) 
	$\alpha$-twisted stable lift of $F$.
\end{enumerate}
\begin{proof}
 To prove \ref{item:lift-ses}, 
 we know
 that $L\pi^{*}F\in D_{P}^{\le 0}$,
 so we have the exact triangle
 \begin{equation*}
 	\tau_{P}^{\le-1} L\pi^{*}F \longrightarrow 
 	L\pi^{*}F \longrightarrow
 	\HH^{0}_{P}(L\pi^{*}F)
 	\xrightarrow{\, +1 \,}\,,
 \end{equation*}
 and by taking the long exact sequence with respect to the standard cohomology $\HH^{p}$,
 	we deduce 
		$$\HH^{0}(\HH^{0}_{P}(L\pi^{*}F)) = \HH^{0}(L\pi^{*}F) = \pi^{*}F\,.$$ 
	If we set $K := \HH^{-1}(\HH^{0}_{P}(L\pi^{*}F))$,
    then the torsion part fitting in \eqref{eq:Per-ses} 
    is $N_{F} := K[1]$.
	By pushing forward,
	we get an exact sequence of coherent sheaves
	\begin{equation*}
		0 \longrightarrow R\pi_{*}N_{F}
		\longrightarrow F
		\longrightarrow \pi_{*}\pi^{*}F
		\longrightarrow 0\,.
	\end{equation*}
	Since $N_{F}=K[1]$, then $R\pi_{*}N_{F} \simeq R^{1}\pi_{*}K$
	is supported on $\Sing(\Sigma)$ by \Cref{lemma:R1-supp};
	as $F$ is torsion-free, one concludes $R\pi_{*}N_{F}=0$ and hence $\pi_{*}\pi^{*}F \simeq F$. 
    Then maximality of $N_{F}$ follows from the definition of 
    the $t$-structure;
    this proves \ref{item:lift-ses}.
    
Assume now $F$ is stable.
Given any exceptional curve $C$, 
from \Cref{lemma:null}\ref{item:null-hom} we know $\Hom(T_{C},\pi^{*}F)=0$,
while on the other hand by left exactness of $\Hom(-,T_{C})$
we see
\begin{equation*}
    \Hom(\pi^{*}F,T_{C}) \subset \Hom(\HH^{0}_{P}(L\pi^{*}F),T_{C}) = 0\,,
\end{equation*}
where the last vanishing follows from adjunction.
Hence, \Cref{prop:Gieseker-stab}\ref{item:stab-b} 
implies $\pi^{*}F$ is $\alpha$-twisted stable.
To show uniqueness, consider a stable lift $E$
and let $P:=\HH^{0}_{P}(L\pi^{*}F)$. 
By adjunction, there exists a map 
$g : P\to E$ which is adjoint to an isomorphism $F\simeq R\pi_{*}E$. 
Since $R\pi_{*}(g)$ is an isomorphism, 
we deduce both $\ker g$ and $\coker g$ are null objects. 
Now, notice that the maximality of $N_{F}$ in \ref{item:lift-ses} implies $\ker g \subset N_{F}$,
thus $N_{F}/\ker g$ is a null subobject of $E$.
As $E$ is stable, then necessarily
$\coker g = 0$ and $N_{F}/\ker g \simeq 0$; 
therefore $E\simeq P/N_{F}=\pi^{*}F$ and \ref{item:lift-stable} follows.
\end{proof}
\end{prop}

We conclude this section with the analysis of the 
Jordan--H\"older decomposition of an object $E \in \Per(\pi)$ 
lifting a stable sheaf $F \in \Coh(\Sigma)$.
This result will be fundamental in the local analysis of
moduli spaces in \Cref{ss:local-moduli}.

\begin{lemma}\label{lemma:filt}
    If $E \in \Per(\pi)$ is such that $F := R\pi_{*}E$ is torsion-free,
    then $E$ has a unique filtration of the form
    \begin{equation*}
        0 \subset N_{E} \subset E'\subset E\,,
    \end{equation*}
    where $N_{E}$ is the maximal null subobject of $E$ 
    and $E'/N_{E} \simeq \pi^{*}F$.
    \begin{proof}
            By definition of $\Per(\pi)$,
            we know $E$ fits in a short exact sequence as in \eqref{eq:Per-ses}.
            Since $F$ is torsion-free,
            by \Cref{lemma:R1-supp} we deduce 
                $R\pi_{*}\HH^{-1}(E)[1]=0$,
                thus $N_{E} := \HH^{-1}(E)[1]$ 
                is null; maximality follows
                from the definition of torsion theory,
                since any null object $N$ lies in $\FF[1]$,
                so any inclusion $N \subset E$
                must factor through the inclusion $N_{E} \subset E$. 
                Moreover, we see that the counit of the adjunction 
                $\HH^{0}_{P} \circ L\pi^{*} \dashv R\pi_{*}$
                yields in $\Per(\pi)$ the following commutative diagram
                \begin{equation*}
                    \begin{tikzcd}
0 \arrow[r] & N_{F} \arrow[r] \arrow[d] & \HH^{0}_{P}(L\pi^{*}F) \arrow[r] \arrow[d] & \pi^{*}F \arrow[r] \arrow[d, "i", hook] & 0 \\
0 \arrow[r] & N_{E} \arrow[r]           & E \arrow[r]                                            & \HH^{0}(E) \arrow[r]         & 0\,,
                    \end{tikzcd}
                \end{equation*}
                where $i$ is injective, for $\ker i$ is a null object
                and $\Hom(\ker i, \pi^{*}F)=0$. We thus deduce there exists
                a filtration
                \begin{equation*}
                    N_{E} \subset E' \subset E\,,
                \end{equation*}
                with $E'/N_{E} \simeq \pi^{*}F$ and $E/E' \simeq \coker i$
                is a maximal null quotient.
    \end{proof}
\end{lemma}

After fixing an $H$-semistable torsion-free sheaf $F \in \Coh(\Sigma)$, 
in order to understand the Jordan--H\"older factors of 
a object $E \in \Per(\pi)$ such that $R\pi_{*}E \simeq F$,
we introduce the class
\begin{equation*}
    \mu(E) := \ch_{1}(E) - \pi^{*}c_{1}(F)\,.
\end{equation*}
Since $\pi_{*}\mu(E) = 0$, then by \ref{lemma:Cl-Pic} we see that
$\mu(E) \in \Lambda_{\Q}$ and it has integral coefficients 
if and only if $c_{1}(F)$ is Cartier.
Moreover, by the filtration of \Cref{lemma:filt}, we see that
\begin{equation}\label{eq:mu-max}
    \mu(E) = \mu(\pi^{*}F) + \ch_{1}(N_{E}) + \ch_{1}(E/E')\,, 
\end{equation}
with $-\ch_{1}(N_{E})$ and $-\ch_{1}(E/E')$ effective divisors by \ref{prop:ker}.

\begin{prop}\label{prop:S-equivalence}
			Let $F$ be an $H$-stable sheaf on $\Sigma$,
            with $c_{1}(F) \in \Pic(\Sigma)$. 
            Then there exists a unique 
            $\pi^{*}H$-polystable $P_{F} \in \Per(\pi)$
            of the form
			\begin{equation*}
				P_{F} := \pi^{*}F \oplus 
				\bigoplus_{\substack{C \subset \Exc(\pi) \\ \text{irreducible}}} \,
				T_{C}^{\oplus \delta_{C}} \,,
			\end{equation*}
            such that $R\pi_{*}P_{F} = F$ and 
            $\ch_{1}(P_{F}) = \pi^{*}c_{1}(F)$.
			Moreover, any other $\pi^{*}H$-semistable lift $E \in \Per(\pi)$ 
            with $\ch_{1}(E) = \pi^{*}c_{1}(F)$ has a Jordan--H\"older filtration with
			graded module
			\begin{equation*}
				\operatorname{gr}(E) \simeq  P_{F}\,.
			\end{equation*}
			In particular, $F$ is perfect if and only if the lift $P_{F}$ is stable.
			\begin{proof}
                We know by \Cref{prop:stable-lift} that $\pi^{*}F \in \Per(\pi)$
				is the unique stable lift of $F$, and since any $T_{C}$ is minimal, then it is clear that any direct sum of the form 
                displayed above is a $\pi^{*}H$-polystable object, 
                whose pushforward is $F$. Thus, we need to verify there
                is one such object with the prescribed first Chern class.
                For each $C \subset \Exc(\pi)$ Riemann--Roch yields
				\begin{equation*}
					\mu(\pi^{*}F) \cdot C = c_{1}(\pi^{*}F) \cdot C
					 = - \hom(\OO_{C}(-1),\pi^{*}F) \le 0\,,
				\end{equation*}
                thus \Cref{lemma:Zariski} 
                ensures that $\mu(\pi^{*}F)$ is an effective divisor.
				This means we can write
                \begin{equation*}
                    \mu(\pi^{*}F) := \sum_{C} \delta_{C} C\,, \quad 
                    \text{with each } \delta_{C} \in \N\,.
                \end{equation*} 
                These coefficients can be computed explicitly
				in terms of $w_{C}:= \hom(\OO_{C}(-1),\pi^{*}F)$: indeed,
				if $A$ denotes the intersection matrix of the ADE configuration on $S$, 
				then for an irreducible exceptional curve $C'$ one computes
				\begin{equation*}
					e_{C'}^{t} A \delta 
					= \sum_{C \subset \Exc(\pi)} \delta_{C} (C \cdot C')
					= \ch_{1}(\pi^{*}F) \cdot C' = -w_{C'}\,,
				\end{equation*}
				where $e_{C'}$ denotes the vector of the standard basis of $\Z^{\Lambda}$,
				so one concludes  $\delta = -A^{-1}w$.
				Notice \Cref{lemma:perf} implies that  
				$w=0$ if and only if $F$
				is perfect, in which case $v(\pi^{*}F) = \pi^{*}v$ and we are done.

                We are left to show that, if $F$ is non-perfect,
                then any semistable lift $E$ with $v(E) = \pi^{*}v$
                has $\gr(E) \simeq P_{F}$. 
                Consider the filtration
                \begin{equation*}
                    N_{E} \subset E' \subset E\,,
                \end{equation*}
                in \Cref{lemma:filt}. 
                From \Cref{lemma:null}
                we know that both $N_{E}$ and $E/E'$ have
                finite length in $\Per(\pi)$ and
                each of them admits a filtration whose simple factors
                are the minimal objects $T_{C}$, 
                thus their multiplicities are determined by the equation $\mu(E) = 0$
                and the claim follows.
			\end{proof}
		\end{prop}

\section{Moduli spaces of perverse coherent sheaves}\label{sec:moduli}

In this final section we construct moduli spaces 
of semistable perverse coherent
sheaves on $S$ and compare them with moduli spaces of sheaves on 
$\Sigma$ to finally prove \Cref{thm:A,thm:B}.
We first show that the relevant moduli stacks admit good moduli
spaces, in the sense of~\cite{Alp13,AHLH23}. 
We then describe precise numerical conditions
for which a small general twist $\alpha$ 
guarantees that $M^{\alpha}_{\Per}(S,\pi^{*}H,\pi^{*}v)$ is an
irreducible holomorphic symplectic manifold;
starting from this,
we will manage to describe $M^{\star}(\Sigma,H,v)$ as a contraction.

For the whole section, 
$\Sigma$ is a projective PSS with minimal resolution 
$\pi \colon S \to \Sigma$, 
and we fix an ample Cartier divisor $H$ on $\Sigma$.

\subsection{Moduli functors}\label{subsec:moduli-functors}

We start by recalling some definitions and results about moduli functors
and their moduli spaces; a great account for the topic is the book \cite{HL10}.
\begin{df}
    Let $X,T$ be schemes over $\C$. 
    A \emph{flat family of coherent sheaves on $X$ over $T$} 
    is a sheaf $\FF \in \Coh(X \times T)$ which is $T$-flat.
    Two flat families $\FF,\FF'$ over $T$ are \emph{equivalent} if
    there exists $L \in \Pic(T)$ such that $\FF' \simeq \FF \otimes \operatorname{pr}_{T}^{*}L$.
\end{df}
Given a projective scheme $X$ and an ample divisor $H$,
we fix a polynomial $P \in \Q[n]$ and define the \emph{moduli functor}
as the contravariant functor
\begin{equation*}
    \MM(X,H,P) : (\mathbf{Sch}/\C)^{op} \longrightarrow \mathbf{Set}
\end{equation*}
which, to a scheme $T$ over $\C$ assigns the set of equivalence
classes $T$-flat families $\FF \in \Coh(X \times T)$ such that, 
for every $t \in T$, the fibre $\FF_{t} $ is
a Gieseker $H$-semistable sheaf with Hilbert polynomial $P_{H}(\FF_{t},n)=P(n)$.
We say that $\MM(X,H,P)$ has a 
\emph{(coarse) moduli space} if there exists
a scheme $M$ that corepresents it, i.e. there is a natural transformation
\begin{equation*}
    \MM(X,H,P) \longrightarrow \Hom(-,M)\,,
\end{equation*}
which is initial among all morphisms to functors of the form $\Hom(-,Z)$,
with $Z \in \mathbf{Sch}/\C$.
The functor $\MM(X,H,P)$ always has a projective coarse moduli space $M(X,H,P)$
\cite[Thm.~{4.3.4}]{HL10}, which can be constructed explicitly
as a GIT quotient of a suitable Quot scheme, and its closed points
are in bijection with S-equivalence classes of $H$-semistable sheaves
with Hilbert polynomial $P$.

Let now $X=\Sigma$. Since by \eqref{eq:Hilbert-Sigma} 
the Hilbert polynomial of $F \in \Coh(\Sigma)$ 
only depends on $\rk(F)$, $c_{1}(F)\cdot H$ and $\chi(\Sigma,F)$,
then fixing the Mukai vector of the sheaf is a more refined invariant:
given $v=(r,[c],a) \in \Halg(\Sigma,\Z)$ with $P_{H}(v) = P$,
we denote by $$\MM(\Sigma,H,v)$$
the subfunctor of $\MM(\Sigma,H,P)$ given by those
families $\FF$ such that $v(\FF_{t})=v$ for every $t\in T$.
Since the Mukai vector $v$ forgets the
torsion of the first Chern class,
there is a decomposition
\begin{equation}\label{eq:decomposition}
	\MM(\Sigma,H,v) = \bigsqcup_{\tau \in \Cl(\Sigma)_{\mathrm{tors}}} \MM(\Sigma,H,v,c+\tau)\,,
\end{equation}
where $c \in \Cl(\Sigma)$ is a fixed class that represents $[c]$ and $\MM(\Sigma,H,v,c+\tau)$ denotes
those families $\FF$ whose fibres $\FF_{t}$ have determinant
\begin{equation*}
    \det \FF_{t}  := (\wedge^{r} \FF_{t})^{\vee \vee} \simeq \OO_{\Sigma}(c+\tau)\,,
\end{equation*}
or equivalently $c_{1}(\FF_{t})=c+\tau$ in $\Cl(\Sigma)$.

In the following we will study the unique piece
consisting of sheaves $F$ with \emph{invertible determinant},
or in other words with $c_{1}(F) \in \Pic(\Sigma)$;
by \Cref{rmk:cartier-c1}, the other components contain no perfect sheaf.
In order to ease notation, we will refer to this piece
as $\MM^{\star}(\Sigma,H,v)$, and its moduli space
will accordingly be denoted as $M^{\star}(\Sigma,H,v)$.

\begin{ex}\label{ex:Kummer-moduli}
Let $A$ be an abelian surface 
and let $\Sigma=A/\iota$ be as in \Cref{ex:Kummer-lattice}.
Fix an ample $H \in \Pic(\Sigma)$ and, 
for an integer $n \ge 0$, consider the Mukai vector $v=(1,0,1-n)$.  
An $H$-semistable sheaf $F$ with $v(F)=v$ is a torsion-free,
hence it embeds in its double dual $F \subset F^{\vee \vee}$,
and being of rank one implies it is $H$-stable. 
Since $[c_{1}(F)]=0$ in $\Cl(\Sigma)/\mathrm{tors}$, 
then there is a torsion class $\tau$ so that 
$F^{\vee\vee} \simeq \OO_{\Sigma}(\tau)$.
Thus, the decomposition \eqref{eq:decomposition} consists of $32$ components, 
one for each $\tau$, whose points
are represented by sheaves $F \subset \OO_{\Sigma}(\tau)$ with colength
\begin{equation*}
	n - 2 + \chi(\OO_{\Sigma}(\tau))\,.
\end{equation*}
For each $\tau$, we may compute the Euler characteristic 
$\chi(\OO_{\Sigma}(\tau))$ on $S$ as follows.
Given any subset $W \subset A[2]$, it holds
\begin{equation*}
    e_{W}\cdot E_{a}=
    \begin{cases}
        -1\,, \quad &\text{if } a \in W \,; \\
        0\,, \quad &\text{if } a \notin W \, .
    \end{cases}
\end{equation*}
Thus, the line bundle $L_{W}:=\OO_{S}(-e_{W})$ has degree $1$ on $E_{a}$
for $a\in W$ and degree $0$ on the other exceptional curves.
It follows that $R^{1}\pi_{*}L_{W}=0$ and that $\pi_{*}L_{W}\simeq\pi_{*}\big(L_{W}(kE_{a})\big)$
for every $k\ge0$ and $a\in A[2]$; 
hence $\pi_{*}L_{W}$ is reflexive of class $\tau_{W} := \pi_{*}e_{W}$ 
so we deduce $\pi_{*}L_{W} \simeq \OO_{\Sigma}(\tau)$.
By adjunction, we can then compute
\begin{equation*}
	\chi(\Sigma, \OO_{\Sigma}(\tau))=\chi(S,L_{W})=2+\frac{e_{W}^{2}}{2}=2-\frac{|W|}{4}=
	\begin{cases}
        2\,, & \text{if } W = \emptyset \,,\\ 
		0\,, & \text{if } W \text{ is an affine hyperplane}\,,\\
		-2\,, & \text{if } W=A[2]\,.
	\end{cases}
\end{equation*}
Therefore:
\begin{itemize}
	\item for $\tau=0$ we find $M^{\star}(\Sigma,H,v)$, whose closed points are the ideal sheaves $I_{Z}$
	of subschemes $Z\subset\Sigma$ of length $n$, 
    i.e.\ the points of $\Hilb^{n}(\Sigma)$;
	\item for each of the $30$ affine hyperplanes $W$, 
    the corresponding component of $M(\Sigma,H,v)$ parametrises
	subsheaves of $\OO_{\Sigma}(\tau_{W})$ of colength $n-2$;
	\item the component corresponding to $W = A[2]$
    parametrises subsheaves of 
    $\OO_{\Sigma}(\tau_{A[2]})$ of colength $n-4$.
\end{itemize}
As an example, for $n=2$ we have 
\begin{equation*}
    M(\Sigma,H,v) = \Hilb^{2}(\Sigma) \sqcup \bigsqcup_{\substack{ W \subset A[2] \\ \text{hyperplane} }} \big\{ [ \OO_{\Sigma}(\tau_{W})] \big\}\,,
\end{equation*}
which is neither connected, nor equidimensional. 
This is the reason why we restrict our attention to the component 
$M^{\star}(\Sigma,H,v)$.
\end{ex}

We now adapt the above definitions of moduli functors 
to the case of perverse coherent sheaves.
As before, let $\pi : S \to \Sigma$ be the minimal resolution of a PSS.
\begin{df}[cf. {\cite[Def.~3.7]{Bri02}, \cite[Def.~{6.5.1}]{Hal14}}]
A \emph{flat family of perverse coherent sheaves} on $S$ over 
a finite type $\C$-scheme $T$ is an object
$\EE\in D^{b}(S\times T)$ such that, 
for every $\iota_{t} : S \times \{t\} \hookrightarrow S \times T$, 
with $t \in T$ a closed point,
the derived restriction $\EE_{t}:=L\iota_{t}^{*}\EE$ lies in $\Per(\pi)$. 
Two families $\EE$, $\EE'$ are \emph{equivalent} 
if there exists  $L\in\Pic(T)$ such that
$\EE'\simeq\EE\otimes\mathrm{pr}_{T}^{*}L$.
\end{df}

After fixing a nef divisor $D$ on $S$, a vector
$w \in \Halg(S,\Z)$ and a twist $\alpha \in \Knum(S) \otimes \Q$, 
we let
\begin{equation*}
    \MM^{\alpha}_{\Per}(S,D,w) : (\mathbf{Sch}/\C)^{op} \longrightarrow \mathbf{Set}
\end{equation*}
be the moduli functor of families of perverse coherent sheaves,
whose fibres are $\alpha$-twisted Gieseker $D$-semistable objects
with Mukai vector $w$. 
For the untwisted case $\alpha=[\OO_{S}]=\pi^{*}[\OO_{\Sigma}]$, 
we drop $\alpha$ from the notation and write $\MM_{\Per}(S,D,w)$.

This moduli problem aims to parametrise objects in
a heart of a bounded $t$-structure of $D^{b}(S)$ 
with respect to a new notion of stability so,
in general, the GIT toolbox is not available to guarantee
the existence of coarse moduli spaces in this
setting. Nevertheless, the more general notion 
of \emph{good moduli space}, introduced by Alper~\cite{Alp13},
is a nice generalisation of the notion of coarse moduli space;
indeed, the closed points of such a space are still
in bijection with S-equivalence classes of 
the moduli problem in question, 
and in addition it is universal in the following sense:
if $\MM \to M$ is a good moduli space, then it is initial among
all morphisms from $\MM$ to algebraic spaces \cite[Thm.~6.6]{Alp13}.
The theory of good moduli spaces has been developed
extensively, mainly due to the remarkable work by
Alper, Halpern-Leistner and Heinloth \cite{AHLH23},
in which they prove the existence of good moduli
spaces for much more general situations than
that of stable sheaves.

\begin{prop}\label{prop:good-moduli}
    The stack $\MM_{\Per}(S,\pi^{*}H,\pi^{*}v)$ 
    admits a separated good moduli space,
    which we will denote by $M_{\Per}(S,\pi^{*}H,\pi^{*}v)$.
    \begin{proof}
        Since the category $\Per(\pi)$ is a tilt of $\Coh(S)$,
        it is bounded with respect to the standard $t$-structure;
        moreover, as it is Noetherian and satisfies
        the generic flatness property (see \Cref{prop:gen-flat}), 
        thus the functor of flat families of perverse coherent sheaves on $S$
        coincides with the stack  $\MM_{\cA}$ of \cite[Ex.~{7.22}]{AHLH23} 
        with $\cA := \mathrm{Ind}(\Per(\pi))$ being
        the Ind-completion of $\Per(\pi)$ (it might be thought of as 
        ``\emph{quasi-coherent} perverse sheaves'').
        This is an algebraic stack, locally of finite type with affine diagonal over $\C$. 
        A Mukai vector  $\nu = \pi^{*}v \in \Halg(S,\Z)$ determines a 
        connected component $\MM_{\cA}^{\nu} \subset \MM_{\cA}$ and,
        once a twist $\alpha \in \Knum(S) \otimes \Q$ is fixed,
        the additive function
        \begin{equation*}
            p_{\nu} : \lvert \MM_{\cA} \rvert \to \Q[n]\,,
            \quad p_{\nu}(F) := \ch_{0}(\nu) P^{\alpha}_{\pi^*H}(F,n) - \ch_{0}(F) P^{\alpha}_{\pi^*H}(\nu,n)\,
        \end{equation*}
        defines the notion of Gieseker $\pi^{*}H$-stability for objects in $\Per(\pi)$.
        By \Cref{prop:Gieseker-stab}, notice $\MM_{\Per}(S,\pi^{*}H,\pi^{*}v)$ is the pre-image via $R\pi_{*}$ of the stack of 
        Gieseker $H$-semistable sheaves $\MM^{\star}(\Sigma,H,v) \subset \MM_{\QCoh(\Sigma)}$, thus $\MM_{\Per}(S,\pi^{*}H,\pi^{*}v) = \MM_{\cA}^{\nu,ss}
        \subset \MM_{\cA}^{\nu}$ is an open substack.
        Moreover, the class of $\pi^{*}H$-semistable perverse sheaves 
        with Mukai vector $\pi^{*}v$ is bounded: indeed, 
        from \Cref{lemma:filt} we know that each 
        $E \in \MM_{\Per}(S,\pi^{*}H,\pi^{*}v)$ is obtained
        as a finite iterated extension of $\pi^{*}F$ by null objects,
        where $F=R\pi_{*}E$ ranges in the bounded family of $H$-semistable
        sheaves of Mukai vector $v$. 
        The number of possible extensions is controlled by the equation $\ch_{1}(N_{E}) + \ch_{1}(E/E') = -\mu(\pi^{*}F)$ so, 
        being the set of classes $\{ \mu(\pi^{*}F)\}$ finite,
        this shows $\MM_{\Per}(S,\pi^{*}H,\pi^{*}v)$ is bounded.
        In particular, it implies it is also quasi-compact,
        hence the claim follows from \cite[Thm.~{7.27}]{AHLH23}.
    \end{proof}
\end{prop}

We will now see that an even stronger result holds for $\MM^{\alpha}_{\Per}(S,\pi^{*}H,w)$, 
if one chooses suitable numerical assumptions on the twist $\alpha$.
In the end, we will prove that both the twisted and the untwisted case have
projective coarse moduli spaces. 
Let us first introduce a notion of generality for polarisations in the ample cone.

\begin{df}\label{df:v-general}
    Fix a vector $v \in \Halg(\Sigma,\Z)$. 
    An ample divisor $H$ is called \emph{$v$-general} if,
    for every $H$-semistable $F$ with $v(F)=v$, 
    then a subsheaf $0 \neq F' \subsetneq F$ satisfies
 	\begin{equation*}
 		\rk(F)P_{H}(F',n)=\rk(F')P_{H}(F,n)
 	  \end{equation*}
    only if $v(F') \in \Q \, v$ in $\Knum(\Sigma) \otimes \Q$.
\end{df}

\begin{lemma}\label{lemma:v-general-exists}
    For any $v \in \Halg(\Sigma,\Z)$,
    there exist $v$-general divisors in $\Amp(\Sigma)$.
    \begin{proof}
        Clearly, if $\rk (\Cl(\Sigma)/\mathrm{tors}) = 1$, then any $H$ is $v$-general,
        so we consider the case the rank is at least $2$.
        First, notice that the Hodge Index Theorem holds 
        for $\Cl(\Sigma)$: indeed, $\Sigma$ is $\Q$-factorial,
        thus $\Cl(\Sigma)_{\Q} = \Pic(\Sigma)_{\Q}$.
        In particular, one can identify $\Cl(\Sigma)_{\R}$ 
        with $\Lambda^{\perp} \subset \NS(S)_{\R}$ via the pullback,
        so one deduces it has signature $(1,\rho(S)-\rk \Lambda - 1)$.
        
        Moreover, the Bogomolov Inequality holds for
        $H$-Gieseker semistable sheaves on $\Sigma$ 
        (for instance, see \cite[Thm.~{7.4}]{Cho25});
        thus, the proofs of \cite[Lemma~{4.C.2} and Thm.~{4.C.3}]{HL10}
        work verbatim, implying that the set of walls defined by the condition
        \emph{$H$ being non $v$-general} is locally finite in $\Amp(\Sigma)_{\R}$.
        As these are codimension $1$ hyperplanes inside $\Amp(\Sigma)_{\R}$,
        which has real dimension at least $2$, then the complement is dense
        and hence we can find integral $v$-general ample classes.
    \end{proof}
\end{lemma}

\begin{assumption}\label{ass:star}
We say that \emph{$(v,H)$ satisfies $(\star)$} if $v=(r,c,a)\in\Halg(\Sigma,\Z)$ is such that
\begin{enumerate}[label=(\roman*)]
\item $r>0$;
\item $c$ is the class of a Cartier divisor, i.e.\ 
it lies in the image of $\Pic(\Sigma)\hookrightarrow\Cl(\Sigma)/\mathrm{tors}$;
\item the class of $v$ in $\Knum(\Sigma)$ is primitive;
\item\label{v-general} $H$ is $v$-general.
\end{enumerate}
\end{assumption}

\begin{lemma}\label{lemma:star}
If $(v,H)$ satisfies $(\star)$, then every $H$-semistable sheaf $F$ with $v(F)=v$ is stable;
moreover, $\pi^{*}v\in\Halg(S,\Z)$ is primitive with $(\pi^{*}v)^{2}=v^{2}$.
\begin{proof}
 Since $F$ is $H$-semistable with $r>0$,
 it is torsion-free, so any non-trivial subsheaf
 $F' \subsetneq F$ is $2$-dimensional.
 If $\rk(F)P_{H}(F',n)=\rk(F')P_{H}(F,n)$, 
 then generality of $H$ implies $v(F')=y\,v$ in $\Knum(\Sigma)$ with 
 $0 < y=\rk(F')/r \le 1$.
 The case $\rk(F')<r$ is impossible, for $v(F')$ is integral and $v$ is primitive.
 Thus $\rk(F')=r$, which means $P_{H}(F')=P_{H}(F)$ and hence $F'=F$,
 so $F$ is stable.
 
 Notice that, if $\pi^{*}v=k\,w$ with $k\in\Z$ and $w \in \Halg(S,\Z)$,
then $v=\pi_{*}\pi^{*}v=k\,\pi_{*}w$ in $\Knum(\Sigma)$, so $k=\pm 1$
and we conclude $\pi^{*}v$ is primitive and $(\pi^{*}v)^{2}=v^{2}$ by \Cref{rmk:pairing-Sigma}.
\end{proof}
\end{lemma}

We consider also the following notion of generality 
for twists and divisors on $S$, as we have done on $\Sigma$.

\begin{df}\label{df:general-twist}
Consider a class $\alpha\in\Knum(S)\otimes\Q$ and a divisor $D \in \NS(S)$.
We say the pair $(\alpha,D)$ is \emph{general} 
with respect to $w \in \Halg(S,\Z)$ if, 
for every $d$-dimensional $\alpha$-twisted $D$-semistable $E \in \Per(\pi)$ with $v(E)=w$,
any subobject $0 \neq F \subsetneq E$ with
$$\lambda_{d}(E)P^{\alpha}_{D}(F,n)=\lambda_{d}(F)P^{\alpha}_{D}(E,n)$$
has $v(F)\in\Q\,w$.
\end{df}

We point out that, as in the classical case, 
the notion of generality is sufficient to guarantee
that semistability and stability coincide.

\begin{lemma}\label{lemma:general-stable}
    If $w$ is a primitive Mukai vector with $\ch_{0}(w) > 0$ 
    and $(\alpha,D)$ is general with respect to $w$,
    then
    \begin{equation*}
        \MM^{\alpha}_{\Per}(S,D,w) = \MM^{\alpha}_{\Per}(S,D,w)^{st}\,.
    \end{equation*}
    \begin{proof}
        Assume $E \in \Per(\pi)$ is $\alpha$-twisted $D$-semistable
        and $F \subset E$ is a subobject with $\lambda_{d}(E)P^{\alpha}_{D}(F,n)=\lambda_{d}(F)P^{\alpha}_{D}(E,n)$.
        By generality, we know there is $l \in \Q$ such that 
        $v(F) = lw$; since $w$ is primitive, one actually has $l \in \Z$.
        Since all perverse coherent sheaves have non-negative $\ch_{0}$,
        one has $\ch_{0}(w) = \ch_{0}(F) + \ch_{0}(E/F) \ge \ch_{0}(F)=l\ch_{0}(w)  \ge 0$.
        Thus, either $l = 0$, in which case $v(F) = 0$ implies $F=0$,
        or $l=1$, which implies $F=E$.
    \end{proof}
\end{lemma}

Consider now a twist $\alpha$, with $v(\alpha)=(\alpha_{0},\alpha_{1},\alpha_{2})$ 
satisfying the following conditions:
\begin{equation}\label{eq:generic-twist}
\alpha_{0}>0,\qquad\alpha_{1}\cdot C>0,\qquad\alpha_{1}\cdot Z_{x}<\alpha_{0},
\end{equation}
for all irreducible curves $C \subset \Exc(\pi)$ and all $x\in\Sing(\Sigma)$.

\begin{lemma}\label{lemma:generic-meaning}
Assume $D \in \Lambda^{\perp}$.
Condition \eqref{eq:generic-twist} holds 
if and only if $P^{\alpha}_{D}(I,n)>0$, for every minimal
object $I$ of $\Per(\pi)$ supported on a fibre of $\pi$; 
these polynomials are the constants
\begin{equation*}
P^{\alpha}_{D}(\OO_{q},n)=\alpha_{0},\qquad P^{\alpha}_{D}(T_{C},n)=\alpha_{1}\cdot C,\qquad
P^{\alpha}_{D}(\OO_{Z_{x}},n)=\alpha_{0}-\alpha_{1}\cdot Z_{x}.
\end{equation*}
In this case there is a local projective generator $G$ of $\Per(\pi)$, in the sense of
\cite[Def.~1.1.3]{Yos13}, with $v(G)\in\Q_{>0}\,v(\alpha)$. In particular, $\alpha$-twisted
stability coincides with $G$-twisted stability in the sense of Simpson \cite[Def.~1.4.1]{Yos13}.
\begin{proof}
In \Cref{prop:minimal} we listed all minimal objects in $\Per(\pi)$, so the
values follow from \eqref{eq:twisted-polynomial}, using that their Mukai vectors are
\begin{equation*}
	v(\OO_{q})=(0,0,1)\,, \quad v(T_{C})=(0,-C,0)\,, \quad v(\OO_{Z_{x}})=(0,Z_{x},1)\,.
\end{equation*}
Choose an integer $m \ge 1$ such that $m \alpha$ is integral, 
and $G_{1}\in D^{b}(S)$ with $v(G_{1})=m v(\alpha)$. Then
$\chi(G_{1},I)=m P^{\alpha}_{D}(I,n)>0$ for all minimal objects $I$ supported on fibres, and
\cite[Prop.~1.1.6(2)]{Yos15} gives a local projective generator $G$ with $v(G)=2mv(\alpha)$.
Since twisted stability is invariant under rescaling the twist by a positive constant, and all
non-zero objects of $\Per(\pi)$ have positive $G$-twisted leading coefficient, the two notions of
stability agree.
\end{proof}
\end{lemma}

Note that the degenerate twists $\alpha=\pi^{*}\beta$ of \Cref{subsec:compare} 
never satisfy \eqref{eq:generic-twist}, since $\alpha_{1}\cdot C=0$; 
yet, we want to perturb them in the direction of $\Lambda$
in order to get a generic twist. 
Consider the open convex cone
\begin{equation*}
	\Lambda^{+}
	:=\{\varepsilon \in \Lambda \otimes \R \, | \,\varepsilon \cdot C>0\,, 
	\text{ for all } C \subset \Exc(\pi) \}\,.
\end{equation*}
Notice it is non-empty: 
if $A_{x}$ is the intersection matrix of the configuration over $x$, 
then $\varepsilon_{x}:=\sum_{i,j}(A_{x}^{-1})_{ij}\,C^{x}_{i}$ satisfies
$\varepsilon_{x} \cdot C^{x}_{j}=1$ for all $j$.

\begin{lemma}[General twist]\label{lemma:general-twist}
	Let $(v,H)$ satisfy $(\star)$.
	For $\varepsilon \in \Lambda^{+} \cap \Lambda_{\Q}$
	and $t \in \Q_{>0}$, let $\alpha_{t} \in \Knum(S) \otimes \Q$ be a class with
	$v(\alpha_{t}) = v(\OO_{S}) + (0,t \,\varepsilon,0)$,
	so that
	\begin{equation*}
		P^{\alpha_{t}}_{\pi^{*}H} = 
		P_{\pi^{*}H} - t\,\varepsilon\cdot \ch_{1} \,.
	\end{equation*}
\begin{enumerate}
\item \label{item:gt-condition}
	For $0 < t \ll 1$, the class $\alpha_{t}$ satisfies \eqref{eq:generic-twist} 
	and every $\alpha_{t}$-twisted semistable object of class $\pi^{*}v$ 
    is $\pi^{*}H$-semistable. On the other hand,
	for every $\pi^{*}H$-stable perfect sheaf $F$ with $v(F)=v$, 
	the sheaf $\pi^{*}F$ is $\alpha_{t}$-twisted stable.
\item \label{item:gt-general}
	For all $0 < t \ll 1$ and $\varepsilon \in \Lambda^{+} \cap \Lambda_{\Q}$, 
	the class $\alpha_{t}$ is general with respect to $(\pi^{*}H,\pi^{*}v)$.
\end{enumerate}
\begin{proof}
	The formula for the Hilbert polynomial follows from \eqref{eq:twisted-polynomial}, 
	since $\varepsilon \cdot \pi^{*}H = 0$; 
	this shows that moving inside $\Lambda^{+} \cap \Lambda_{\Q}$ 
	only changes the constant term.
	Moreover, it is enough to consider 
    $0 < t < 1/\max\{\varepsilon \cdot Z_{x} \mid x \in \Sing(\Sigma)\}$ 
	to guarantee $\alpha_{t}$ satisfies \eqref{eq:generic-twist}.
	Thus, we assume $t$ is small enough. 

    Let us now consider $E \in \Per(\pi)$ with $v(E) = \pi^{*}v$.
	For any non-trivial subobject $F \subsetneq E$, we set
	\begin{equation*}
		p_{\pi^{*}v}^{t}(F) 
		:= rP^{\alpha_{t}}_{\pi^{*}H}(F,n) - \ch_{0}(F)P^{\alpha_{t}}_{\pi^{*}H}(\pi^ {*}v,n)\,;
	\end{equation*}
	thus, one computes
	\begin{equation*}
		p_{\pi^{*}v}^{t}(F) 
		= p_{\pi^{*}v}^{0}(F) - rt\varepsilon \cdot \mu(F) \,.
	\end{equation*}
	This shows that the variation of $t$ affects only the constant
	term of the polynomial; in particular, $\alpha_{t}$-semistability
    guarantees that the degree $1$ coefficient of $p_{\pi^{*}v}^{t}(F)$
    is non-positive 
    (in other words, $E$ is slope semistable with respect to $\pi^{*}H$).
    Now we want to prove that there exists $t_{0} > 0$ such that, 
    for any $t < t_{0}$, if $E$ is $\alpha_{t}$-twisted semistable,
    then it is also untwisted semistable.
    First, notice that for any destabilising subobject $F \subset E$,
    $p_{\pi^{*}v}^{0}(F)$ is necessarily a positive
    constant, hence $p_{\pi^{*}v}^{0}(F) \ge 1$ because 
    it has integral coefficients;
    moreover, it yields a non-trivial destabilising subsheaf 
    $G := R\pi_{*}F \subsetneq R\pi_{*}E$.
    Since $R\pi_{*}E$ is slope semistable with respect to $H$,
    then by Grothendieck's Lemma \cite[Grothendieck's Lemma~{1.7.9}]{HL10}
    the family of destabilising subsheaves 
    $$\{ G \subset R\pi_{*}E \ | \ E \in \MM_{\Per}(S,\pi^{*}H,\pi^{*}v) \text{ and } p^{0}_{\pi^{*}H}(\pi^{*}G) > 0\}$$ 
    is bounded.
    From the equation \eqref{eq:mu-max}, we notice
    \begin{equation*}
        \varepsilon \cdot \mu(F) \le \varepsilon \cdot \mu(\pi^{*}G)\,,
    \end{equation*}
    and hence the values $\varepsilon \cdot \mu(F)$ have a uniform upper bound.
    It follows there exists a small enough $t_{0}>0$
    so that, for all $F \subset E$,
    it holds $r t_{0} \varepsilon \cdot \mu(F) < p_{\pi^{*}v}^{0}(F)$.
    This bound is uniform as long as $E \in \Per(\pi)$ has $v(E) = \pi^{*}v$,
    hence for all $t < t_{0}$ the claim holds.

	We now prove the second assertion of \ref{item:gt-condition}:
    assume $F$ is a perfect $H$-stable sheaf, so that
	$\pi^{*}F$ is (untwisted) stable by \Cref{prop:stable-lift}.
	Thus, for any non-trivial $G \subsetneq \pi^{*}F$ 
    it holds $p_{\pi^{*}v}^{0}(G)<0$ and yields a subsheaf 
	$0 \ne R\pi_{*}G \subsetneq F$. By the previous boundedness argument, 
	the set $\varepsilon \cdot \mu(G)$ 
    has a uniform lower bound as $G$ varies, 
    thus there exists $t_{0}>0$ for which,
	we see that $\pi^{*}H$-stability implies
	\begin{equation*}
		p_{\pi^{*}v}^{t_{0}}(G) = p_{\pi^{*}v}^{0}(G) - rt_{0}\varepsilon \cdot \mu(G) < 0\,.
	\end{equation*}

	To show \ref{item:gt-general}, 
	let $E \in \Per(\pi)$ be $\alpha_{t}$-semistable with $v(E) = \pi^{*}v$.
    By letting $t$ be very close to zero, we may assume
    that any subobject necessarily has both 
    $p_{\pi^{*}v}^{0}(G) = 0$ and $\varepsilon \cdot \mu(G) = 0$.
    By part \ref{item:gt-condition},
    we know $E$ is $\pi^{*}H$-semistable and hence $R\pi_{*}E$ is $H$-stable
    because of the assumption $(\star)$ (see \ref{lemma:star}):
    this implies that either $R\pi_{*}G = 0$ or $R\pi_{*}G = R\pi_{*}E$.
    Notice that $G$ cannot be null, otherwise $p_{\pi^{*}v}^{t}(G)<0$
    for any $t>0$; hence it follows that $E/G$ is null.
    But then
	\begin{equation*}
		v(G) = \pi^{*}v + (0,\mu(G),0) \,,
	\end{equation*}
    where $\mu(G) = -\ch_{1}(E/G)$ is effective, thus the condition
    $\varepsilon \cdot \mu(G) = 0$ forces $\mu(G) = 0$.
    We conclude $G=E$, so $E$ is $\alpha_{t}$-twisted stable.
\end{proof}
\end{lemma}

As a consequence, \Cref{lemma:general-twist}\ref{item:gt-condition} implies there
is an inclusion of stacks $\MM_{\Per}^{\alpha} \subset \MM_{\Per}$,
which by the universal property of good moduli spaces induces a morphism
\begin{equation*}
    q : M^{\alpha}_{\Per}(S,\pi^{*}H,\pi^{*}v)
        \longrightarrow M_{\Per}(S,\pi^{*}H,\pi^{*}v)\,,
\end{equation*}
which maps any $\alpha$-twisted stable object $E$ to its S-equivalence class
$[E]$ with respect to untwisted semistability.
To understand this map, we exploit the work of Yoshioka \cite{Yos13,Yos15}
on moduli of perverse sheaves on K3 surfaces, who proved that
the stack of twisted semistable perverse sheaves has a projective coarse moduli space.

\begin{thm}\label{thm:generic-HK}
	Assume that $(v,H)$ satisfies $(\star)$ and set $w:=\pi^{*}v$. 
	Let $\alpha=\alpha_{t}$ be a small general twist, 
    as in \Cref{lemma:general-twist}\ref{item:gt-general}.
\begin{enumerate}
\item \label{item:HK-exist}
	There is a projective coarse moduli scheme $M^{\alpha}_{\Per}(S,\pi^{*}H,\pi^{*}v)$ of
	$\alpha$-twisted semistable perverse coherent sheaves 
	of Mukai vector $w$ \cite[Prop.~1.4.3]{Yos13}.
\item \label{item:HK-Yoshioka}
	There are a K3 surface $Y$, a Mukai vector $w'\in\Halg(Y,\Z)$ with $\rk(w')>0$ and a
	$w'$-general ample divisor $H'$ on $Y$ such that \cite[Cor.~2.8.4]{Yos15}
	\begin{equation*}
		M^{\alpha}_{\Per}(S,\pi^{*}H,\pi^{*}v)\simeq M(Y,H',w')\,.
	\end{equation*}
	The isomorphism is induced by a composition of Fourier--Mukai transforms, 
	which are isometries of Mukai lattices; 
	hence $w'$ is primitive with $(w')^{2}=w^{2}=v^{2}$.
\item \label{item:HK-HK}
	The space $M^{\alpha}_{\Per}(S,\pi^{*}H,\pi^{*}v)$ is non-empty if and only if $v^{2}\ge-2$; 
	moreover, for $v^{2} \ge 0$ it is an irreducible holomorphic symplectic manifold 
	of dimension $v^{2}+2$ and $\mathrm{K3}^{[n]}$ deformation type \cite[Thm.~8.1]{Yos01}. 
\end{enumerate}
\begin{proof}
By \Cref{lemma:generic-meaning}, $\alpha$-twisted stability is $G$-twisted stability for a local
projective generator $G$, so \cite[Prop.~1.4.3]{Yos13} applies to our situation;
being $\alpha$ general by \Cref{lemma:general-twist}\ref{item:gt-general}, 
then \ref{item:HK-Yoshioka} follows from \cite[Cor.~2.8.4]{Yos15}. 
Since $w'$ is primitive, then part \ref{item:HK-HK} follows from \ref{item:HK-Yoshioka} and
a theorem of Yoshioka \cite[Thm.~8.1]{Yos01}.
\end{proof}
\end{thm}

The map $q$ is not the only comparison between moduli spaces we may consider:
on the other side we have $M^{\star}(\Sigma, H,v)$ on the singular surface.
Indeed, by Base Change one can show that, 
for any family of perverse sheaves $\EE \in D^{b}(S \times T)$,
the pushforward $R(\pi \times \id_{T})_{*}\EE$ defines a family
of coherent sheaves on $\Sigma$ \cite[Prop.~3.9]{Bri02};
this also preserves stability by \cref{prop:Gieseker-stab},
so there is a well defined map 
\begin{equation*}
    R\pi_{*} : \MM_{\Per}(S, \pi^{*}H,\pi^{*}v) \longrightarrow \MM^{\star}(\Sigma, H,v)\,,
\end{equation*}
which induces a morphism between their moduli spaces.
Hence, there is the following commutative diagram of moduli:
\begin{equation}\label{eq:diagram}
    \begin{tikzcd}
            \MM^{\alpha}_{\Per}(S, \pi^{*}H,\pi^{*}v) \ar[r, hook] \ar[d]
            & \MM_{\Per}(S, \pi^{*}H,\pi^{*}v) \ar[d] \ar[r, "R\pi_{*}"]
            & \MM^{\star}(\Sigma, H,v) \ar[d] \\
            M^{\alpha}_{\Per}(S, \pi^{*}H,\pi^{*}v) \ar[r, "q"]
            & M_{\Per}(S, \pi^{*}H,\pi^{*}v) \ar[r, "p"]
            & M^{\star}(\Sigma, H,v) \,,
    \end{tikzcd}
\end{equation}
Our next goal is to understand the geometry of $q$ and $p$.

\subsection{Local structure of moduli spaces}\label{ss:local-moduli}
We first focus on the map $q$. 
In the following, we keep the running assumption that $(\alpha, \pi^{*}H)$ 
is general with respect to $\pi^{*}v$
as in \Cref{lemma:general-twist}, where $(v,H)$ satisfies $(\star)$.
We have seen in \Cref{prop:S-equivalence} that,
once a Mukai vector $v$ is fixed,
an $H$-stable sheaf on $\Sigma$ determines uniquely
the S-equivalence class of its $\pi^{*}H$-semistable lifts
of Mukai vector $\pi^{*}v$.
Moreover, \Cref{lemma:general-twist} shows that $q$ is one-to-one
over the locus parametrising $\pi^{*}H$-stable perverse objects,
whose direct image is a perfect sheaf. 
It remains to understand what happens on non-perfect stable sheaves.
First, we fix some notation: as always,
we assume $(v,H)$ satisfies $(\star)$ and we consider $[F] \in M^{\star}(\Sigma,H,v)$. 
Let $\delta = (\delta_{C})_{C \subset \Exc(\pi)}$ be as 
in \Cref{prop:S-equivalence}, and define $m_{F}$ by
    \begin{equation*}
        2m_{F} := (\pi^{*}v)^{2}+\mu(\pi^{*}F)^{2}+2
        = v^{2}+ \delta^{t} A \delta + 2 \,,
    \end{equation*}
where we recall that 
\begin{equation*}
    \mu(F) = \ch_{1}(\pi^{*}F) - \pi^{*}c = \sum_{C \subset \Exc(\pi)} \delta_{C} C\,.
\end{equation*}
Notice that the summands of the polystable lift $P_{F}$ are all simple,
and in particular their extension groups have the following dimensions:
\begin{align*}
	\ext^{1}(\pi^{*}F,\pi^{*}F) = 2m_{F}\,, \quad
	w_{C} := \ext^{1}(T_{C},\pi^{*}F)\,, 
	 \quad 
	\ext^{1}(T_{C},T_{C'})= 
	\begin{cases}
		0\,, \quad &\text{if } C = C'\,; \\
		C \cdot C'\,, &\text{otherwise}\,,
	\end{cases}
\end{align*}
where $w_{C}$ can be computed by $w = -A\delta$.

In order to study the local nature of $q$,
we need to distinguish between two cases,
according to the square of $v$ being negative or not.

    \begin{lemma}\label{lemma:negative-square}
        Assume $(v,H)$ satisfies $(\star)$ and $v^{2} < 0$.
        Then $M^{\star}(\Sigma,H,v) \ne \emptyset$ if and only if $v^{2}=-2$,
        in which case it consists of a single (isomorphism class of a) perfect sheaf.
        In particular, both $q$ and $p$ are isomorphisms.
        \begin{proof}
            Since by $(\star)$ we have $\ch_{1}(v) \in \Pic(\Sigma)$
            and $S$ is a K3 surface, then $v^{2} = (\pi^{*}v)^{2}$ is even,
            thus $v^{2} \le -2$. If $v^{2}=-2$,
            then by \Cref{thm:generic-HK} we know that
            $M_{\Per}^{\alpha}$ consists
            of a single $\alpha$-twisted stable object $E$
            and hence $M^{\star}(\Sigma,H,v)$ is non-empty,
            for it contains $[R\pi_{*}E]$.
            
            Conversely, assume there exists a 
            stable sheaf $[F] \in M^{\star}(\Sigma,H,v)$;
            in particular, by \Cref{prop:S-equivalence}
            there exists a polystable perverse sheaf 
            $P_{F} = \pi^{*}F \oplus E'$ such that 
            $[P_{F}] \in M_{\Per}$ and $R\pi_{*}P_{F}=F$.
            Since $\pi^{*}F$ is simple (see \Cref{prop:stable-lift}),
            then $v(\pi^{*}F)^{2} + 2 = \ext^{1}(\pi^{*}F,\pi^{*}F) \ge 0$.
            On the other hand, it holds
            \begin{equation*}
               -2 \ge v^{2} 
                = v(\pi^{*}F)^{2} - \delta^{t} A \delta
                \ge -2 - \delta^{t} A \delta
                \ge -2\,,
            \end{equation*}
            hence $v^{2} = -2$.
            Notice this forces $\delta = 0$ because $A$ is negative definite,
            hence $P_{F} = \pi^{*}F$ is stable and $F$ is perfect.
            Since untwisted stable objects are also $\alpha$-twisted stable,
            then $M_{\Per}=M_{\Per}^{\alpha} = \{[\pi^{*}F]\}$
            and $M^{\star}(\Sigma,H,v)$ is the reduced point $\{[F]\}$.
        \end{proof}
    \end{lemma}

Assume now $v^{2} \ge 0$ and 
fix $[F]\in M^{\star}(\Sigma,H,v)$.
We study the germ of $M_{\Per}(S,\pi^{*}H,\pi^{*}v)$ at $[P_{F}]$ 
by comparing it with a quiver variety, 
following the strategy of Arbarello--Sacc\`a \cite{AS18,AS25}.
Here, it is essential that $S$ is a K3 surface. 
As in \cite[Prop.~6.1]{AS18}, 
we can associate to $F$ the \emph{Ext-quiver} $\QQ_{F}$,
defined as follows:
its vertices are $\infty$, corresponding to $\pi^{*}F$, 
and the curves $C$ with $\delta_{C}>0$, corresponding to the factors $T_{C}$
appearing in $P_{F}$;
there are $m_{F}$ loops at $\infty$, $w_{C}$ arrows from $\infty$ to $C$,
and one arrow between $C$ and $C'$ whenever $C\cdot C'=1$ (with any orientation). Thus $\QQ_{F}$
consists of the Dynkin diagrams of the singular points restricted to the support of $\delta$,
all joined to the vertex $\infty$; 
then one builds the double quiver $\overline{\QQ}_{F}$ by adding, 
for each existing arrow $l$ of $\QQ_{F}$,
an arrow $l^{*}$ in the opposite direction. 
We recall that a \emph{representation of $\overline{\QQ}_{F}$} is a 
choice of a complex vector space $V_{i}$, for each vertex $i$,
and a linear map $A_{l} \in \Hom(V_{t(l)},V_{h(l)})$ for each edge $l$,
where $t(l)$ and $h(l)$ denote, respectively, the starting vertex of $l$ and its ending.
Thus, one collects the dimensions of such space in a 
\emph{dimension vector} $d \in \Z \oplus \Z^{\Lambda}$, 
where the first component refers to the vertex $\infty$.
Finally, we define the \emph{space of $d$-dimensional representations of $\overline{\QQ}_{F}$}
as
\begin{equation*}
	\Rep(\overline{\QQ}_{F}, d) := \bigoplus_{\substack{l \text{ edge} \\ \text{of } \QQ_{F}}} 
	\Hom(V_{t(l)},V_{h(l)}) \oplus \Hom(V_{h(l)},V_{t(l)})\,,
\end{equation*}
which comes with a natural \emph{moment map}
\begin{equation*}
\mu : \Rep(\overline{\QQ}_{F},d)\longrightarrow \End(d)_{0}\,,\quad
	\sum_{l}(A_{l},B_{l})	\longmapsto	\sum_{l}[A_{l},B_{l}]\,.
\end{equation*}
Now, going back to the polystable object $P_{F}$,
we will identify $\Ext^{1}(P_{F},P_{F})$ with the space of representations
of $\overline{\QQ}_{F}$ of dimension $d=(1,\delta)$ (see \Cref{thm:quiver}),
while the automorphisms of $P_{F}$ can be identified with
\begin{equation*}
	\Aut(P_{F}) \simeq G(d):=\C^{*} \times \prod_{C \subset \Exc(\pi)}\GL(\delta_{C})\,.
\end{equation*}
Notice that $G(d)$ acts on $\Rep(\overline{\QQ}_{F},d)$ by conjugation, 
preserving its natural symplectic form.
After fixing a character $\theta : G(d) \to \C^{*}$, 
we define the \emph{quiver variety}
\begin{equation*}
	\fM_{\theta}(\QQ_{F},d):=\mu^{-1}(0) \, \git_{\theta} \, G(d)\,.
\end{equation*}

\begin{thm}\label{thm:quiver}
Assume that $(v,H)$ satisfies $(\star)$, with $v^{2} \ge 0$, and fix $F\in M^{\star}(\Sigma,H,v)$. 
Then there is an isomorphism of analytic germs
\begin{equation*}
	\big(M_{\Per}(S,\pi^{*}H,\pi^{*}v),[P_{F}]\big)
	\simeq \big(\fM_{0}(\QQ_{F},d),0\big) \,.
\end{equation*}
\begin{proof}
	We can apply verbatim the proof of \cite[Prop.~3.1]{AS25} 
	because it only uses the existence of the good moduli space 
	and the \'{e}tale slice, so we recall it here.
	
	The polystable object $P_{F}$ defines a closed point $[P_{F}]$ of $M_{\Per}$, 
	with linearly reductive stabiliser $G(d)=\Aut(P_{F})$. 
	The \'{E}tale Slice Theorem \cite{AHR20} and the theory of Kuranishi families 
	give a $G(d)$-equivariant isomorphism of analytic germs between a slice 
	at $P_{F}$ and $(\kappa^{-1}(0),0)$, where 
	$$\kappa : \Ext^{1}(P_{F},P_{F})\to\Ext^{2}(P_{F},P_{F})_{0}$$ 
	is a Kuranishi map; 
	after taking quotients, as in  \cite[Prop.~4.4]{AS18} and \cite[Prop.~3.1]{AS25}, 
	one deduces an isomorphism 
	$$(M_{\Per},[P_{F}])\simeq(\kappa^{-1}(0)\git G(d),0)\,.$$
	By the very general result in  \cite{CPZ24}, 
	the DG-algebra $R\Hom(P_{F},P_{F})$ is formal; 
	therefore $\kappa$ can be replaced by its quadratic part 
\begin{equation*}
	\Ext^{1}(P_{F},P_{F})\to\Ext^{2}(P_{F},P_{F})_{0}\,, \quad \kappa_{2}(e) = e \cup e\,.
\end{equation*}

	By the argument in \cite[Prop.~6.1]{AS18}, there are $G(d)$-equivariant isomorphisms
	\begin{equation*}
		\Ext^{1}(P_{F},P_{F})\simeq\Rep(\overline{\QQ}_{F},d),\qquad
		\Ext^{2}(P_{F},P_{F})\simeq\gl(d)^{\vee},
	\end{equation*}
	under which $\kappa_{2}$ corresponds to the moment map $\mu$,
	hence $(M_{\Per},[P_{F}])\simeq(\fM_{0}(\QQ_{F},d),0)$.
\end{proof}
\end{thm}

\begin{cor}\label{cor:local}
In the setting of \Cref{thm:quiver}, the following hold:
\begin{enumerate}
\item \label{item:local-normal}
$M_{\Per}(S,\pi^{*}H,\pi^{*}v)$ is normal and locally irreducible, 
of dimension $v^{2}+2$ at
$[P_{F}]$;
\item \label{item:local-dense}
the stable locus $\NN$ is dense in a neighbourhood of $[P_{F}]$;
\item \label{item:local-smooth}
$[P_{F}]$ is a smooth point if and only if $F$ is perfect.
\end{enumerate}
\begin{proof}
	To prove the local properties of the moduli space,
	we use the quiver theoretical criteria developed by Crawley-Boevey,
	so we need to recall some notations from \cite[\S~{2}]{CB01}.
	Given any quiver $\QQ$, with vertex set $I$ and edges $L$, one defines the 
	\emph{Ringel form on $\Z^{I}$} as
		\begin{equation*}
	  		\{-,-\} : \Z^{I} \times \Z^{I} \longrightarrow \Z\,, \quad 
	  		\{\alpha,\beta\} := \sum_{i \in I} \alpha_{i} \beta_{i} 
	  		- \sum_{l \in L} \alpha_{t(l)} \beta_{h(l)}\,.
	  	\end{equation*} 
	  and denote by $(\alpha,\beta):=\{\alpha,\beta\} + \{\beta,\alpha\}$ its symmetrisation.
	  The \emph{Tits form} associated to $\QQ$ is defined as 
	  $q(\alpha) := \frac{1}{2}(\alpha,\alpha)$ and Crawley-Boevey sets $p(\alpha):=1-q(\alpha)$.
	  For the quiver $\QQ_{F}$, one can compute the function $p$
	  on a dimension vector $\gamma' = (\gamma_{\infty},\gamma) \in \Z \oplus \Z^{\Lambda}$ as
	  \begin{align*}
	  		p(\gamma') &= 
	  		1 + \left( \sum_{\substack{l \in L \\ h(l) = \infty}} \gamma_{\infty}\gamma_{t(l)} - \gamma_{\infty}^{2} \right)
	  		+ \left( \sum_{\substack{l \in L \\ h(l) \ne \infty}} \gamma_{h(l)} \gamma_{t(l)} - \sum_{\substack{i \in I \\ i \ne \infty}}\gamma_{i}^{2} \right) \\
	  		&= 1 + (m_{F} - 1)\gamma_{\infty}^{2} 
	  		+ \left( \sum_{C \subset \Exc(\pi)} w_{C} \gamma_{C} \right)\gamma_{\infty}
	  		+ \left( \sum_{C \cdot C'=1} \gamma_{C}\gamma_{C'} - \sum_{C \subset \Exc(\pi)}\gamma_{C}^{2} \right) \\
	  		&= 1 + (m_{F} - 1)\gamma_{\infty}^{2} 
	  		+ (w \cdot \alpha)\gamma_{\infty}
	  		+ \frac{1}{2} \gamma^{t}A\gamma\,.
	  \end{align*}
	  By exploiting that $A\delta = -w$, 
	  it holds in particular
	  \begin{equation*}
	  	2p(d) = 2m_{F} + w \cdot \delta = v^{2} + 2\,,
	  \end{equation*}
	  and for dimension vectors of the form $(0,\gamma)$ one has 
	  \begin{equation*}
	  	2p(0,\gamma) = 2 + \gamma^{t} A \gamma\,.
	  \end{equation*}
	  
	  First, we show that $d$ is a positive root, 
	  for it belongs to the \emph{fundamental region}:
	  indeed, $d$ has non negative entries and it is connected,
	  for all vertices are joined with $\infty$; 
	  moreover, if $e_{i}$ denotes the standard basis vector
	  with $1$ on the vertex $i$, 
	  then for every irreducible exceptional curve $C$ one computes
	  \begin{equation*}
	  	(d,e_{C}) = 2\delta_{C} - \sum_{C \cdot C' = 1} \delta_{C'} - w_{C}
	  	 = -e_{C}^{t}A\delta - w_{C} = w_{C} - w_{C} = 0\,,
	  \end{equation*}
	  while at the $\infty$ vertex it holds
	  \begin{align*}
	  	(d,e_{\infty}) &= 2 - 2m_{F} - \sum_{C}\sum_{\substack{ l \text{ edge} \\  h(l)=C }} \delta_{C} \\
	  	&= 2 - 2m_{F} - \sum_{C} w_{C} \delta_{C} = -v^{2} \le 0\,,
	  \end{align*}
	  proving $d$ is a root.
	  
	  Now, for any decomposition $d = (1, \delta) = \beta^{(1)} + \dots + \beta^{(r)}$ 
	  into positive roots $\beta^{(j)} \in \N^{I}$,
	  we may assume $\beta^{(1)} = (1,\delta')$, while all the others
	  $\beta^{(j)} = (0,\beta_{j})$ are real roots 
    for some Dynkin quiver inside $\QQ_{F}$. 
	  By the formula shown before, 
	  it is clear that $p(\beta^{(j)}) = 0$ for $j \ge 2$ and hence
	  \begin{equation*}
	  	2 \left(p(d) - \sum_{j=1}^{r} p(\beta^{(j)}) \right)
	  	= w \cdot \delta - 2 w \cdot \delta' - (\delta')^{t}A\delta'
	  	= - (\delta - \delta')^{t} A (\delta - \delta') > 0
	  \end{equation*}
	  because $A$ is negative definite and $\delta \ne \delta'$.
	  Then \cite[Thm.~{1.2}]{CB01} applies and we deduce that
	  $\mu^{-1}(0)$ is a reduced and irreducible complete intersection, 
	  whose simple representations form a dense open subset.
	  Moreover, \cite[Thm.~{8.3}]{CB03} guarantees that $\fM_{0}(\QQ_{F},d)$ is normal,
	  of dimension $2p(d) = v^{2}+2$, which proves \ref{item:local-normal}.
	   
	   The isomorphism of \Cref{thm:quiver} is $G(d)$-equivariant 
       and preserves stabilisers, so in particular it matches points with stabiliser $\C^{*}$, i.e. stable objects with simple representations; this gives \ref{item:local-dense}.
	   Moreover, if one fixes decomposition $d=\beta^{(1)} + \dots +\beta^{(r)}$ 
	   into positive roots $\beta^{(j)}$ satisfying the property of 
	   \cite[Thm.~{1.2}]{CB01}, all semisimple representations of $\overline{\QQ}_{F}$ with this prescribed decomposition type
       form an irreducible locally closed subset \cite[Thm.~{1.3}]{CB01};
       thus, such decompositions determine a stratification 
       of $\fM_{0}(\QQ_{F},d)$.
       By \cite[Thm.~{1.2}]{BS21}, the quiver variety $\fM_{0}(\QQ_{F},d)$ is a symplectic singularity and \cite[Thm.~{1.9}]{BS21} states that
       the strata just mentioned are in one-to-one correspondence
       to its symplectic leaves.
       
	    Via this correspondence, 
        the polystable object $P_{F}$ is mapped to the 
        trivial representation $0$, 
	    which corresponds to the semisimple representation of type 
	    $d = e_{\infty} + \sum_{C} \delta_{C} e_{C}$;
        now, the stratum of representations of this type
        has codimension 
        \begin{equation*}
            2p(d) - 2p(e_{\infty}) - 2\sum_{C}p(e_{C}) 
            = -\delta^{t} A \delta = -\mu(\pi^{*}F)^{2}\,.
        \end{equation*}
		One then concludes that $0$ represents a smooth point 
        if and only if it is a simple representation,
        which is equivalent to $\mu(\pi^{*}F)=0$ i.e. $\delta=0$, 
		proving \ref{item:local-smooth}.
\end{proof}
\end{cor}

\subsection{Main results}

Let us now turn to the global picture. 
First, we notice that the three moduli spaces in \eqref{eq:diagram}
all share an irreducible open sublocus,
upon which the maps $q$ and $p$ restrict to isomorphisms.
Let us define
\begin{equation*}
    \PP \subset M^{\star}(\Sigma,H,v)
\end{equation*}
the substack of stable \emph{perfect} sheaves, 
and consider
\begin{equation*}
    \NN := \MM_{\Per}(S,\pi^{*}H,\pi^{*}v)^{st} \subset \MM_{\Per}(S,\pi^{*}H,\pi^{*}v)
\end{equation*}
the open substack of stable perverse sheaves.
Now, by \Cref{lemma:general-twist} it is clear
that a $\pi^{*}H$-stable object is also twisted stable,
thus $\NN$ is also an open substack of $\MM_{\Per}^{\alpha}(S,\pi^{*}H,\pi^{*}v)$.
Since both substacks parametrise stable objects,
in particular they admit good moduli, denoted by the same calligraphic letters.

\begin{lemma}\label{lemma:perf-locus}
    Assume that $(v,H)$ satisfies assumption $(\star)$.
    Then
    \begin{equation*}
        \NN = p^{-1}(\PP) = \{[\pi^{*}F]\mid F\in\PP\}
    \end{equation*}
    and $p$ restricts to an isomorphism $p|_{\NN} : \NN \simeq \PP$.
\begin{proof}
	In fact, we show the substacks $\NN\subset\MM_{\Per}$ and 
	$\PP\subset\MM^{\star}(\Sigma,H,v)$ are isomorphic.
	Indeed, $R\pi_{*}$ is defined on families by \cite[Prop.~3.9]{Bri02}, 
	and $L\pi_{T}^{*} := L(\pi \times \id_{T})^{*}$ maps 
	a flat family $\FF  \in \Coh(\Sigma \times T)$ of perfect sheaves 
	to a family of perverse coherent sheaves, since 
	for every $t \in T$ one has the isomorphisms
	\begin{equation*}
		(L\pi_{T}^{*}\FF)\vert_{t} \simeq L\pi^{*}\FF_{t} \simeq \pi^{*}\FF_{t}\,,
	\end{equation*}
	where the last step is a consequence of \Cref{lemma:Lpi-perfect},
	and $\pi^{*}\FF_{t}$ is stable by \Cref{prop:stable-lift}.
	On the one hand, $\Sigma$ having rational singularities
	guarantees $R\pi_{T*}L\pi_{T}^{*}\FF\simeq\FF$;
	on the other, if $E \in \Per(\pi)$ is stable of class $\pi^{*}v$,
	then in particular $\ch_{1}(E)=\pi^{*}c \in \Lambda^{\perp}$, 
	so by \Cref{prop:stable-perf} we know that $R\pi_{*}E$ is perfect and $E\simeq\pi^{*}R\pi_{*}E$;
	this means that, for a family of stable perverse sheaves $\EE$ on $S$ over $T$,
	 the counit $L\pi_{T}^{*}R\pi_{T*}\EE\to\EE$ is an isomorphism fibrewise,
	 hence it is an isomorphism. This proves that $R\pi_{*}$ is an isomorphism
	 of stacks, whose inverse is $L\pi^{*}$,
	 so the coarse moduli spaces $\NN$ and $\PP$ are isomorphic as well.
\end{proof}
\end{lemma}

\begin{cor}\label{cor:perfect-smooth}
An $H$-stable perfect sheaf $F$ 
represents a smooth point $[F] \in M^{\star}(\Sigma,H,v)$.
\begin{proof}
    This follows from \Cref{cor:local}\ref{item:local-smooth} and \Cref{lemma:perf-locus}.
    Alternatively, one can see it directly by deformation theory 
    of sheaves on $\Sigma$ as in \cite[Prop.~{3.1}]{FM25}:
    for $E = \pi^{*}F \in \NN$, it holds $\End(E)=\C$ and $\Ext^{2}(E,E)\simeq\End(E)^{\vee}=\C$, so the
    traceless obstruction space vanishes and $\NN$ is smooth at $[E]$
    by \cite[Thm.~{4.5.4}]{HL10},
    and the claim follows by \Cref{lemma:perf-locus}. 
\end{proof}
\end{cor}

\begin{prop}\label{prop:q}
Assume that $(v,H)$ satisfies $(\star)$ with $v^{2}\ge-2$, 
and let $\alpha=\alpha_{t}$ be a twist as in
\Cref{lemma:general-twist}. Then the morphism 
\begin{equation*}
	q: M_{\Per}^{\alpha}(S,\pi^{*}H,\pi^{*}v) \longrightarrow 
	M_{\Per}(S,\pi^{*}H,\pi^{*}v)
\end{equation*}
is surjective and birational. 
In particular, it is proper.
\begin{proof} 
	The assumption $v^{2} \ge -2$ guarantees 
    $M^{\alpha}_{\Per}$ is non-empty, 
	irreducible and projective (see \Cref{thm:generic-HK}). 
    The case $v^2=-2$ has been dealt in \Cref{lemma:negative-square};
    so we consider $v^{2} \ge 0$.
	Thus, $q(M^{\alpha}_{\Per})$ is closed and contains
	the open subset $\NN$; 
	now, by the quiver description \Cref{cor:local}\ref{item:local-dense}
	we know $\NN$ is dense in $M_{\Per}$, so we deduce $q$ is surjective.
	Moreover, it is birational because it is an isomorphism over $\NN$.
	The last claim follows by \cite[Tag~{08AJ}]{Stacks} 
	from the fact that $M^{\alpha}_{\Per}$ is proper 
	and $M_{\Per}$ is separated and of finite type over $\C$ (see \Cref{prop:good-moduli}).
\end{proof}
\end{prop}

\begin{prop}\label{prop:p}
Assume that $(v,H)$ satisfies $(\star)$.
Then $R\pi_{*}$ induces a finite morphism
\begin{equation*}
p : M_{\Per}(S,\pi^{*}H,\pi^{*}v)\longrightarrow M^{\star}(\Sigma,H,v)\,,
\end{equation*}
which is bijective on closed points.
\begin{proof}
By \Cref{prop:S-equivalence}, the S-equivalence class of $E$ is uniquely
determined by $R\pi_{*}E$, which means $p$ is injective;
on the other hand, for every $[F]\in M^{\star}(\Sigma,H,v)$ the polystable object
$P_{F}$ of \Cref{prop:S-equivalence} defines a point of $M_{\Per}$ mapping to $[F]$,
hence $p$ is bijective on closed points.
As the domain of $p$ is proper and its target is separated,
then $p$ is a proper map \cite[Tag~{01W0}]{Stacks}.
Since $p$ has finite fibres, it is also quasi-finite;
thus, Zariski's Main Theorem \cite[Tag~{082K}]{Stacks} yields $p$ is finite.
\end{proof}
\end{prop}

\begin{cor}\label{cor:projective}
    The good moduli space $M_{\Per}(S,\pi^{*}H,\pi^{*}v)$
    is a projective scheme.
	\begin{proof}
        A finite morphism is affine, 
        hence it follows $M_{\Per}$ is a scheme.
        Moreover, being $M^{\star}(\Sigma,H,v)$ projective
        and $p$ finite, then an ample line bundle $\OO(1)$
        yields an ample bundle $p^{*}\OO(1)$ on $M_{\Per}$,
        thus we conclude it is projective.
	\end{proof}
\end{cor}

Now that we have a fair understanding of moduli spaces,
we summarise the results proven so far in the two main
theorems stated in the introduction.
Unfortunately, at present we do not know a criterion to determine 
under which conditions $M^{\star}(\Sigma,H,v)$ is reduced, 
so we will consider the scheme $M^{\star}(\Sigma,H,v)_{\mathrm{red}}$
with its reduced structure when needed.

\begin{thm}\label{thm:main-irr}
Assume that $(v,H)$ satisfies $(\star)$. 
Then $M^{\star}(\Sigma,H,v)\neq\emptyset$ if and only if $v^{2}\ge-2$. In this case:
\begin{enumerate}
\item \label{item:main-irr}
$M^{\star}(\Sigma,H,v)$ is irreducible of dimension $v^{2}+2$;
\item \label{item:main-perf}
the perfect locus $\PP \subset M^{\star}(\Sigma,H,v)$ is open and smooth;
on the other hand, the locus of non-perfect sheaves $M^{\star}(\Sigma,H,v) \setminus \PP$
is the image of the singular locus of $M_{\Per}(S,\pi^{*}H,\pi^{*}v)$;
\item \label{item:main-norm}
$M_{\Per}(S,\pi^{*}H,\pi^{*}v)$ is the normalisation of
$M^{\star}(\Sigma,H,v)_{\mathrm{red}}$.
\end{enumerate}
\begin{proof}
    The space $M^{\star}(\Sigma,H,v)$ contains the open subset $\PP \simeq \NN$,
	which is non-empty if and only if $v^{2} \ge -2$ by \Cref{lemma:negative-square} and \Cref{prop:q}.
	The morphism $p$ is finite and bijective on closed points (\Cref{prop:p}),
	so in particular it is a homeomorphism, thus \ref{item:main-irr} follows
	from irreducibility of $M_{\Per}$. 
	Item \ref{item:main-perf} is \Cref{cor:local} and \Cref{lemma:perf-locus}.
	
	To prove \ref{item:main-norm}, notice that $M_{\Per}$ 
	is normal by the local quiver description \Cref{cor:local}\ref{item:local-normal}.
	Since $p$ is an isomorphism over the dense open subset $\PP$,
	it is a finite and birational morphism onto $M^{\star}(\Sigma,H,v)_{\mathrm{red}}$,
	hence Zariski's Main Theorem implies $p$ is the normalisation.
\end{proof}
\end{thm}

\begin{thm}\label{thm:main-PSV}
Assume that $(v,H)$ satisfies $(\star)$ with $v^{2}\ge0$. 
Then the normalisation of $M^{\star}(\Sigma,H,v)_{\mathrm{red}}$ is a
projective primitive symplectic variety of dimension $v^{2}+2$, and
\begin{equation*}
q : M^{\alpha}_{\Per}(S,\pi^{*}H,\pi^{*}v)\longrightarrow M_{\Per}(S,\pi^{*}H,\pi^{*}v)
\end{equation*}
is a symplectic resolution by an irreducible holomorphic symplectic manifold of $\mathrm{K3}^{[n]}$-type. 
\begin{proof}
By \Cref{thm:generic-HK}, $M^{\alpha}_{\Per}$ is an irreducible holomorphic symplectic manifold of
$\mathrm{K3}^{[n]}$-type, and $q$ is a proper birational morphism onto 
$M_{\Per}$, which is the normalisation of $M_{\mathrm{red}}$ by \Cref{thm:main-irr}. 
Hence, the claim follows from \Cref{lemma:PSV-contraction}. 
\end{proof}
\end{thm}

\begin{rmk}[The symplectic form on the perfect locus]\label{rmk:form}
On a perfect sheaf $ F \in \PP \subset M^{\star}(\Sigma,H,v)$, 
the symplectic form of \Cref{thm:main-PSV} is, up to a scalar, given by
\begin{equation*}
	\Ext^{1}(F,F)\times\Ext^{1}(F,F)
	\longrightarrow
	\Ext^{2}(F,F)\xrightarrow{\ \tr\ }H^{2}(\Sigma,\OO_{\Sigma}) \simeq \C\,,
\end{equation*}
defined by Serre duality as in \cite[Prop.~3.2]{FM25}. 
Fantechi and Mir\'o-Roig prove that this form is closed when $(\Sigma,H)$ is
smoothable \cite[Thm.~3.8]{FM25}, which is the case for ADE singularities by
\cite[Prop.~5.18 and Thm.~5.12]{FM25}. 
\end{rmk}

\begin{rmk}[Hilbert schemes]\label{rmk:Hilb}
For $v=(1,0,1-n)$ the closed points of $M^{\star}(\Sigma,H,v)$ are the ideal sheaves $I_{Z}$ of
subschemes of length $n$, because a rank one reflexive sheaf with trivial Weil class is
$\OO_{\Sigma}$. In this case $(\star)$ holds for every $H$, and \Cref{thm:main-PSV} says that the
normalisation of $\Hilb^{n}(\Sigma)_{\mathrm{red}}$ is a PSV of dimension $2n$, 
dominated by an irreducible holomorphic symplectic manifold of $\mathrm{K3}^{[n]}$-type. 
This is consistent with \cite[Prop.~7.6]{GPP26}, 
where $\Hilb^{n}(\Sigma)$ itself is shown to be a PSV.
In particular, $\Hilb^{n}(\Sigma)$ is reduced 
and normal by \cite[Prop.~7.1]{GPP26}
(see also \cite{CGSS21} for the local quiver description), thus in this case 
    $$M_{\Per} \simeq \Hilb^{n}(\Sigma)_{\mathrm{red}}\,.$$ 
We expect this to happen in general, i.e. 
    that \Cref{prop:p} yields in fact an isomorphism with $M^{\star}(\Sigma,H,v)_{\mathrm{red}}$.
\end{rmk}


\appendix
\section{Bridgeland stability}\label[appendix]{ax:Bridgeland}

The moduli functors of semistable perverse sheaves
can also be seen as an instance of moduli of \emph{Bridgeland semistable complexes} 
in the following way. For any non-zero $E\in\Per(\pi)$, 
one defines its \emph{slope with respect to $\pi^{*}H$} as 
\begin{equation*}
	\mu_{\pi^{*}H}(E) := \frac{\ch_{1}(E)\cdot\pi^{*}H}{\ch_{0}(E)}
\end{equation*}
if $\ch_{0}(E) \neq 0$,  and $+\infty$ otherwise. 
As in the construction of Arcara--Bertram~\cite{AB13}, 
for $\tau \in \NS(S) \otimes \Q$,
one tilts $\Per(\pi)$ with respect to the torsion pair
    \begin{align*}
    \TT^{\tau}&:=\{E\in\Per(\pi)\mid\mu_{\pi^{*}H}(Q)>\tau\cdot\pi^{*}H\ \text{for all quotients } E\twoheadrightarrow Q\},\\
    \FF^{\tau}&:=\{E\in\Per(\pi)\mid\mu_{\pi^{*}H}(K)\le\tau\cdot\pi^{*}H\ \text{for all subobjects } K\subset E\},
    \end{align*}
obtaining a heart $\Per^{\tau}(\pi):=\langle\FF^{\tau}[1],\TT^{\tau}\rangle$, 
which is Noetherian \cite[Cor.~4.6]{Cho25}. 
If $\tau$ satisfies \eqref{eq:generic-twist}, then
\begin{equation*}
    Z_{\tau,s}(E):=\big\langle e^{\tau+is\pi^{*}H},v(E)\big\rangle\,,\quad \text{with } s\gg1,
\end{equation*}
defines a stability function on $\Per^{\tau}(\pi)$, 
while for $\tau \in \Lambda^{\perp}_{\Q}$ this is just a \emph{weak stability function},
for it vanishes on $\ker R\pi_{*}$. 

\begin{df}
	Let $\cA \subset D^{b}(S)$ be the heart of a bounded $t$-structure
	and consider a pair $\sigma = (\cA, Z)$, 
	where $Z : \Knum(\cA) \to \C$ is a weak stability function.
	An object $E \in \cA$ is \emph{$\sigma$-semistable (in the sense of Bridgeland)}
	if, for every subobject $0 \ne F \subsetneq E$, it holds
	\begin{equation*}
		\Im\left(Z(F) \overline{Z(E)}\right) \le 0\,.
	\end{equation*}
	In case the inequality is strict for all non-trivial subobjects,
	then $E$ is \emph{$\sigma$-stable}.
\end{df}

In case $\tau$ satisfies \eqref{eq:generic-twist},
then one can prove that there exists a positive constant $C > 0$
so that the quadratic form $Q : \Knum(S) \to \R$ 
defined by
\begin{equation*}
    Q := (\ch_{1}^{2} - \ch_{0} \ch_{2}) + C(\pi^{*}H \cdot \ch_{1})^{2}
\end{equation*}
satisfies the support property for $Z_{\tau,s}$ 
with respect to the lattice $\Knum(S)$,
so that the pair $\sigma_{\tau,s}=(\Per^{\tau}(\pi), Z_{\tau,s})$ 
is a stability condition in $\Stab^{\dagger}(S)$ \cite[Thm.~{5.9}]{Cho25}; 
otherwise, Chou showed that for $\tau \in \Lambda^{\perp}$ the support property 
holds with respect to $\Knum(S)/\ker R\pi_* \simeq \Knum(\Sigma)$ 
and hence it defines a \emph{weak stability condition} $\sigma_{0,s}$ 
in the sense of \cite[\S~{14.1}]{BLM+21}. In fact, 
it was already noticed by Bridgeland \cite[Lemma~{13.1}]{Bri08}
that this defines an element lying on the boundary of the
set of \emph{geometric} conditions:
\begin{equation*}
    U(S) := \{ \sigma = (\cA,Z) \in \Stab(S) \,|\, \OO_{p} \in \cA \text{ is stable with }\Im Z(\OO_{p}) = 0\,, \text{ for all } p \in S \}\,.
\end{equation*}

All hearts introduced above satisfy openness and generic flatness \cite[Prop.~{8.6}]{Cho25}, and in fact one can prove that both $\MM(S,{\sigma}_{\tau,s}, w)$
and $\MM(S,{\sigma}_{0,s}, w)$ are Artin stacks of finite type over $\C$ \cite[Prop.~{8.11}]{Cho25}. 
In particular,
they admit good moduli spaces so that, 
when $\sigma_{\tau,s}$ is close to $\sigma_{0,s}$,
there is a diagram
    \begin{equation*}
        \begin{tikzcd}
            \MM(S,\sigma_{\tau,s}, w) \ar[r, hook] \ar[d]
            & \MM(S,\sigma_{0,s}, w) \ar[d] \\
            M(S,\sigma_{\tau,s}, w) \ar[r, "q"]
            & M(S,\sigma_{0,s}, w) \,,
        \end{tikzcd}
    \end{equation*}
where the top row is an open inclusion and $q$ is surjective.

\begin{thm}[Large Volume Limit]\label{thm:LVL}
    Let $w = (r,c,a) \in \Halg(S,\Z)$ be a vector such that 
	\begin{equation*}
	    	r > 0\,, \quad  (c-r\tau) \cdot \pi^{*}H > 0\,,
	 \end{equation*}   
    and consider a twist $\alpha \in \Knum(S) \otimes \Q$
    with $v(\alpha) = (1,\tau,1)$, where $\tau \in \NS(S)_{\Q}$ 
    is either such that  $\tau \in \Lambda^{\perp}$, or $\tau$ satisfies \eqref{eq:generic-twist}.
	Assume $E \in  D^{b}(S)$ has $v(E) = w$.
	Then $E \in \Per^{\tau}(\pi)$ is $\sigma_{\tau,s}$-semistable
	for all $s \gg 0$ if and only if 
	$E \in \Per(\pi)$ is $\alpha$-twisted Gieseker $\pi^{*}H$-semistable.
    \begin{proof}
       	We are in the same numerical assumptions of \cite[Prop.~{14.2}]{Bri08}
       	and the same proof applies in our case, 
       	by replacing $\Coh(S)$ with the category $\Per(\pi)$;
        we recall it here for completeness.
        
    	Let us first introduce some notation: 
    	for any $F \in D^{b}(S)$ with $v(F) = (r',c', a')$, 
    	the degree $1$ coefficient of
    	its Hilbert polynomial $P^{\alpha}_{\pi^{*}H}(F,n)$ is
    	\begin{equation*}
    		\lambda_{1}(F) = (c' - r'\tau) \cdot \pi^{*}H\,,
    	\end{equation*}
    	and after setting $R(F) := c' \cdot \tau - a'-r'(\tau^{2}/2)$,
    	then one can rewrite its central charge as
    		\begin{equation*}
    	 		Z_{\tau,s}(F) = r's^{2}\frac{H^{2}}{2} + R(F) 
    	 		+ i \, s \lambda_{1}(F)\,.
    	 	\end{equation*} 
    	In particular, Bridgeland stability of $E$ depends on the sign of
    	\begin{align*}
    		\Phi_{s}(F) &:= \Im(Z_{\tau,s}(F) \overline{Z_{\tau,s}(E)}) 
        	= \Re(Z_{\tau,s}(E))\Im(Z_{\tau,s}(F)) - \Re(Z_{\tau,s}(F))\Im(Z_{\tau,s}(E)) \\
        	&= \frac{H^{2}}{2}  \left[(rc'-r'c) \cdot \pi^{*}H \right]  s^{3} 
        	- \left[ \lambda_{1}(E)R(F) - \lambda_{1}(F)R(E) \right] s \,,
    	\end{align*}
    	as $F$ varies in $\Per^{\tau}(\pi)$, 
    	while Gieseker semistability is controlled by
    	\begin{align*}
        	p_{w}^{\alpha}(F) &:= rP^{\alpha}_{\pi^{*}H}(F,n)-r'P^{\alpha}_{\pi^{*}H}(E,n)
        	= \left[(rc'-r'c) \cdot \pi^{*}H \right] n 
        	- \left[rR(F) - r'R(E)  \right]\,,
    	\end{align*}
    	for $F \in \Per(\pi)$. Moreover, notice that in case 
    	$r'>0$ and $\mu_{\pi^{*}H}(F) = \mu_{\pi^{*}H}(E)$,
    	then $p_{w}^{\alpha}(F)$ is a constant and
    	the two notions just introduced are related by the equation
    	\begin{equation}\label{eq:same-slope}
    		\Phi_{s}(F) = \frac{\lambda_{1}(E)}{r} p_{w}^{\alpha}(F) s\,.
    	\end{equation}

        Recall that any $G \in \Per(\pi)$ has $\ch_{0}(G) \ge 0$, 
        hence if $Z_{\tau,s}(G) \ne 0$, then for $s > 0$ large
        its phase has the following behaviour:
        \begin{equation*}
            \lim_{s \to +\infty} \frac{1}{\pi} \arg Z_{\tau,s}(G) =
            \begin{cases}
                0\,, \quad &\text{if } G \text{ is $2$-dimensional}; \\
                \frac{1}{2}\,, \quad &\text{if } G \text{ is $1$-dimensional}; \\
                1\,, \quad &\text{if } G \text{ is $0$-dimensional}.
            \end{cases}
        \end{equation*}
        Let $E$ be a $\sigma_{\tau,s}$-semistable object for all $s \gg 0$, 
        with $v(E) = w$.
        By definition of the tilt, in $\Per^{\tau}(\pi)$ there is a short exact sequence
        \begin{equation*}
            0 \to \HH^{-1}_{P}(E)[1] \to E \to \HH^{0}_{P}(E) \to 0\,,
        \end{equation*}
        with $\HH^{-1}_{P}(E) \in \FF^{\tau}$ and $\HH^{0}_{P}(E) \in \TT^{\tau}$.
        The formula for the phase forces $\HH^{-1}_{P}(E) = 0$:
        indeed, if it was non-zero, then it would be a $2$-dimensional object because 
        $\HH^{-1}_{P}(E) \in \FF^{\tau}$; as $Z(\HH_{P}^{-1}(E)[1]) = -Z(\HH^{-1}_{P}(E))$,
        this would imply the phase of $\HH_{P}^{-1}(E)[1]$ tends to $1$ for $s \to + \infty$,
        contradicting Bridgeland semistability of $E$.
        Hence, $E$ is a perverse coherent sheaf and the same
        argument for the phase as before shows that any subobject $K \subset E$
        with $Z_{\tau,s}(K) \ne 0$ must be $2$-dimensional. 
        Assume that in $\Per(\pi)$ there is an exact sequence
        \begin{equation*}
            0 \longrightarrow F \longrightarrow E \longrightarrow Q \longrightarrow 0\,,
        \end{equation*}
        with $F$ a destabilising subobject, i.e. $p_{w}^{\alpha}(F)>0$;
        in particular, this implies $Z(F) \ne 0$.
        Up to replacing $F$ with its first Harder--Narasimhan factor,
        we may assume $F$ is Gieseker semistable, hence
        it holds $\mu_{\pi^{*}H}(F) \ge \mu_{\pi^{*}H}(E) > \tau \cdot \pi^{*}H$,
        and we see the above is an exact sequence also in $\TT^{\tau}$.
       	Thus, as $E$ is Bridgeland semistable,
       	this forces $\mu_{\pi^{*}H}(F) = \mu_{\pi^{*}H}(E)$, 
       	but then equation \eqref{eq:same-slope} shows $\Phi_{s}(F) > 0$,
       	leading to a contradiction.
		Thus, we conclude $E$ is $\alpha$-twisted Gieseker $\pi^{*}H$-semistable.
        
        Conversely, assume $E \in \Per(\pi)$ is $\alpha$-twisted Gieseker $\pi^{*}H$-semistable.
        In particular, any quotient $E \twoheadrightarrow Q$ with $\ch_{0}(Q) > 0$
        has slope $\mu_{\pi^{*}H}(Q) \ge \mu_{\pi^{*}H}(E) > \tau \cdot \pi^{*}H$,
        which guarantees $E \in \TT^{\tau}$; in particular, 
        it is an object in the heart $\Per^{\tau}(\pi)$.
        Now, any short exact sequence in this heart
        \begin{equation*}
            0 \to F \to E \to Q \to 0
        \end{equation*}
        yields the long exact sequence of perverse sheaves
        \begin{equation*}
            0 \to \HH^{-1}_{P}(Q) \to F \overset{f}{\longrightarrow} 
            E \to \HH^{0}_{P}(Q) \to 0\,, 
        \end{equation*}
        with $\HH^{-1}_{P}(Q) \in \FF^{\tau}$ 
        and $\HH^{0}_{P}(Q) \in \TT^{\tau}$.
        We want to show that, for $s \gg 0$, it holds 
		\begin{equation*}
		        \Phi_{s}(F) = \Phi_{s}(\HH^{-1}_{P}(Q)) + \Phi_{s}(\im f) \le 0\,,
		\end{equation*}
        hence it is enough to show that both terms are non-positive.
        For $\HH^{-1}_{P}(Q)$, by definition of $\FF^{\tau}$ it follows
        that the $s^{3}$ coefficient of $\Phi_{s}(\HH^{-1}_{P}(Q))$ is negative,
   		so this value is eventually negative for $s \to +\infty$.
        In case $Z(\im f) = 0$, we are done;
        otherwise, since $E$ is semistable, one has $p_{w}^{\alpha}(\im f) \le 0$.
        If $\mu_{\pi^{*}H}(\im f) < \mu_{\pi^{*}H}(E)$, 
        then again  $\Phi_{s}(\im f) \to -\infty$; on the other hand,
        if $\mu_{\pi^{*}H}(\im f) = \mu_{\pi^{*}H}(E)$, 
        then $\Phi_{s}(\im f) \le 0$ by \eqref{eq:same-slope}.
        This proves there exists $s_{0} > 0$ so that, 
        for all $s > s_{0}$ one has $ \Phi_{s}(F) \le 0$;
        to conclude $E$ is $\sigma_{\tau,s}$-semistable we have to 
        prove the threshold $s_{0}$ is uniform, for all subobjects $F \subset E$ in $\Per(\pi)$;
        now, the same argument in \cite[Lemma~{14.3}]{Bri08} shows that,
        for all non-zero $G \subset F$ in $\Per(\pi)$, 
        the set of values of $a(G) - \ch_{1}(G) \cdot \tau$
        is bounded above, implying that, for fixed $s$, the term
        $-(\lambda_{1}(E)R(G)-\lambda_{1}(G)R(E))$ is bounded below as $G$ varies,
        so the claim follows.
    \end{proof}
\end{thm}

The condition $c \cdot \pi^{*}H > r\tau \cdot \pi^{*}H$ 
is not actually restrictive: indeed, for any $m \in \Z$,
the autoequivalence
\begin{equation*}
    - \otimes \OO_{S}(m\pi^{*}H) : D^{b}(S) \longrightarrow D^{b}(S)
\end{equation*}
restricts to an exact autoequivalence of $\Per(\pi)$;
by the very definition of $P^{\alpha}_{\pi^{*}H}$,
it is easy to see that it also preserves twisted $\pi^{*}H$-semistability.
Thus, tensoring for a high enough power $m\gg0$ yields an isomorphism
\begin{equation*}
    M_{\Per}^{\alpha}(S,\pi^{*}H,\pi^{*}v) \simeq 
    M_{\Per}^{\alpha}(S,\pi^{*}H,w)
\end{equation*}
where $w := e^{m\pi^{*}H}\pi^{*}v$ now has the property 
$\ch_{1}(w) \cdot \pi^{*}H > \ch_{0}(w)\tau \cdot \pi^{*}H$.
Thus, for $\alpha \in \Knum(S) \otimes \Q$ with $v(\alpha)=(1,\tau,1)$
as in \Cref{thm:LVL}, we notice for all $s \gg 0$ 
there are isomorphisms
\begin{equation*}
    M_{\Per}^{\alpha}(S,\pi^{*}H,\pi^{*}v) \simeq 
    M_{\Per}^{\alpha}(S,\pi^{*}H,w) \simeq 
    M(S,\sigma_{\tau,s},w) \simeq 
    M(S,\sigma_{\tau',s},\pi^{*}v)\,,
\end{equation*}
where we set $\tau':= \tau-m\pi^{*}H$.
Via these identifications, the morphism $q$ can
be seen as the wall-crossing happening when $\tau'$ falls
on the line $\Q \, \pi^{*}H$:
\begin{equation*}
    \begin{tikzcd}
        {M_{\Per}^{\alpha}(S,\pi^{*}H,\pi^{*}v)} \arrow[r, "\sim"] \arrow[d, "q"'] & {M(S,\sigma_{\tau',s},\pi^{*}v)} \arrow[d] \\
{M_{\Per}(S,\pi^{*}H,\pi^{*}v)} \arrow[r, "\sim"]                          & {M(S,\sigma_{0,s},\pi^{*}v)}    \,.
    \end{tikzcd}
\end{equation*}



\end{document}